\documentclass[11pt,a4paper]{article}
\usepackage[margin=26mm]{geometry}
\usepackage{amsmath,amssymb,amsthm,mathtools}
\usepackage[T1]{fontenc}
\usepackage{lmodern,microtype}
\usepackage[colorlinks=true,linkcolor=blue,citecolor=blue,urlcolor=blue]{hyperref}
\usepackage{enumitem,needspace}
\usepackage{tikz}
\hypersetup{pdftitle={The exact existence range for a mixed local--nonlocal Lane--Emden equation},pdfauthor={Zixuan Wang, Jiongduo Xie}}
\setlist{nosep}
\allowdisplaybreaks[2]
\newtheorem{theorem}{Theorem}[section]
\newtheorem{lemma}[theorem]{Lemma}
\newtheorem{proposition}[theorem]{Proposition}
\numberwithin{equation}{section}
\newcommand{\R}{\mathbb R}
\newcommand{\dd}{\,\mathrm d}
\newcommand{\dist}{\operatorname{dist}}
\title{A Sharp Liouville Theorem and Existence of Positive Solutions
for the Mixed Local--Nonlocal Lane--Emden Equation}
\author{Zixuan Wang \and Jiongduo Xie}
\date{}
\DeclareUnicodeCharacter{FE01}{}
\begin{document}
\maketitle
\begin{abstract}
We determine the exact range of exponents for which the mixed
local--nonlocal Lane--Emden equation
\[
-\Delta u+(-\Delta)^s u=u^q \qquad \text{in }\R^n
\]
admits a positive classical solution, where $n\ge3$, $0<s<1$,
and $q>1$.
We prove that such a solution exists if and only if
$q>q_s:=(n+2s)/(n-2s)$, without imposing any boundedness,
decay, or finite-energy assumption.
In particular, the addition of the local Laplacian rules out
positive solutions at the fractional Sobolev exponent.
In the subcritical case, we derive a directional first variation
inequality via continuous Steiner symmetrization, working directly
with the weak formulation.
At the critical exponent, we combine a localized dilation estimate,
Kelvin comparison, and a Pohozaev identity on balls with a
multiscale packing argument for superlevel sets.
For $q_s<q<q_1:=(n+2)/(n-2)$, we obtain a positive radial ground
state. For $q\ge q_1$, every positive classical solution has
infinite mixed Dirichlet energy, and a bounded radial positive
solution exists for every prescribed positive value at the origin.
\end{abstract}



\section{Introduction}

We study the equation
\begin{equation}\label{eq:main}
-\Delta u+(-\Delta)^s u=u^q\qquad\text{in }\R^n,\qquad
n\ge3,\quad 0<s<1,\quad q>1.
\end{equation}
The two diffusion terms have different Sobolev exponents,
\begin{equation}\label{eq:exponents}
q_s=\frac{n+2s}{n-2s},\qquad q_1=\frac{n+2}{n-2}.
\end{equation}
We normalize $(-\Delta)^s$ to have Fourier symbol $|\xi|^{2s}$.
We call $u$ a classical entire solution if it satisfies
\eqref{eq:main} pointwise and belongs to $C^2(\R^n)\cap L_{2s}$, where
\[
L_{2s}=\left\{u\in L^1_{\rm loc}(\R^n):
\int_{\R^n}\frac{|u(x)|}{1+|x|^{n+2s}}\dd x<\infty\right\}.
\]
\Needspace{8\baselineskip}
\begin{theorem}[The whole-space existence range]\label{thm:main}
	Let $n\ge3$ and $0<s<1$.
	\begin{enumerate}[label=\textup{(\roman*)}]
		\item If $1<q\le q_s$, every nonnegative classical entire solution
		of \eqref{eq:main} is zero.
		\item If $q>q_s$, equation \eqref{eq:main} admits a bounded positive
		classical solution $u$ that is radial and nonincreasing in $|x|$.
		It satisfies $u(x)\le C(n,s,q)|x|^{-2s/(q-1)}$ for $|x|\ge1$.
		If $q\ge q_1$, one can prescribe $u(0)=h$ for any $h>0$.
	\end{enumerate}
\end{theorem}

For the pure equations, positive entire solutions already exist at
the corresponding Sobolev exponent, where they are the explicit
bubbles \cite{GS,CGS,CL,CLO,CLZ}. For the mixed equation the large-scale
limit singles out $q_s$. At this exponent the coefficient of the
local term tends to zero under rescaling, yet the local term
excludes positive entire solutions.

The inequality $-\Delta u+(-\Delta)^s u\ge u^q$ has positive
supersolutions for $q>n/(n-2s)$. Guo, Li and Xie \cite{GLX} showed
that this is the exact range for positive distributional supersolutions
and constructed smooth bounded examples. In particular, throughout
$n/(n-2s)<q\le q_s$ the inequality admits positive supersolutions,
whereas Theorem~\ref{thm:main} excludes positive solutions of the
equation. For related kernels and mixed orders see \cite{KL,DPQ}.

Finite energy distinguishes the two existence regimes in
Theorem~\ref{thm:main}. Let $\mathcal E_s$ denote the completion of
$C_c^\infty(\R^n)$ in the norm
\begin{equation}\label{eq:energy-space}
\|v\|_{\mathcal E_s}^2=\|\nabla v\|_2^2
+\|(-\Delta)^{s/2}v\|_2^2 .
\end{equation}
The norms on the right are taken over $\R^n$. For a classical solution,
finite mixed Dirichlet energy means that
both $\int_{\R^n}|\nabla u|^2$ and the fractional energy in
\eqref{eq:gagliardo} are finite. The two Sobolev inequalities and
interpolation give $\mathcal E_s\hookrightarrow L^{q+1}$ when
$q_s\le q\le q_1$. In the open interval $q_s<q<q_1$ we use the weak
formulation
\[
\int \nabla u\cdot\nabla\phi\dd x
+\int(-\Delta)^{s/2}u\,(-\Delta)^{s/2}\phi\dd x
=\int |u|^{q-1}u\phi\dd x\qquad(\phi\in\mathcal E_s).
\]
The odd extension of the power includes signed competitors. A ground
state minimizes the action
\begin{equation}\label{eq:action}
v\longmapsto \frac12\|v\|_{\mathcal E_s}^2
-\frac1{q+1}\int_{\R^n}|v|^{q+1}\dd x
\end{equation}
among all nonzero weak solutions.

\begin{theorem}[Finite-energy solutions]\label{thm:energy}
	Let $n\ge3$ and $0<s<1$.
	\begin{enumerate}[label=\textup{(\roman*)}]
		\item For $q_s<q<q_1$, every nonnegative weak solution in $\mathcal E_s$
		has a bounded classical representative and satisfies the identities
		\eqref{ex:ground-identities}. The solution in
		Theorem~\ref{thm:main}\textup{(ii)} can be chosen to be a ground state.
		\item For $q\ge q_1$, every positive classical entire solution of
		\eqref{eq:main} has infinite mixed Dirichlet energy.
	\end{enumerate}
\end{theorem}

For a positive solution of finite energy, let $A=\|\nabla u\|_2^2$
and $B=\|(-\Delta)^{s/2}u\|_2^2$. Testing by truncations of $u$
and then applying the dilation identity to its Green representation
gives
\[
A+B=\int u^{q+1},\qquad
\frac n{q+1}=\frac{(n-2)A+(n-2s)B}{2(A+B)} .
\]
Both energies are positive. The last expression lies strictly between
$(n-2)/2$ and $(n-2s)/2$, which gives precisely $q_s<q<q_1$.
Section~\ref{sec:existence} derives both identities with no boundedness
assumption on $u$. For mixed Pohozaev identities in inhomogeneous
Sobolev spaces see \cite{AG}. The homogeneous energy case at $q=q_1$
was treated by Biswas, Chakraborty and Das \cite{BCD}.

Su, Hajaiej and Shi \cite{SHS} established variational existence
between $q_s$ and $q_1$ and boundedness under growth assumptions
covering the pure power. Hajaiej and Su \cite{HS} related the
ground states to a sharp mixed Gagliardo--Nirenberg inequality.
Related zero-mass problems appear in \cite{Bao,CGH}. Barrios,
Barrios, Del Pezzo and Quaas \cite{BDPQ} established the existence
of positive radial finite-energy solutions for $q_s<q<q_1$
and conjectured that no positive entire solution exists for
$1<q<q_s$ without any additional integrability assumption
\cite[Conjecture~1.4]{BDPQ}.
Theorem~\ref{thm:main} confirms their conjecture for
\eqref{eq:main} and settles the endpoint $q=q_s$ as well. For $q\ge q_1$ we
prescribe the value at the center of a ball and solve for a constant
exterior value. A one-sided dilation inequality
\cite{RSnonexistence,Biswas} shows that this constant is positive.
Applying the operator to the negative power $u_R^{1-q}$ of the
ball solution gives an upper bound on its exterior value which tends
to zero as the radius $R$ increases. The value at the origin is fixed throughout the
construction.

\medskip
\noindent\emph{Independent work.}
While preparing this manuscript for submission, we became aware
of the recent preprint of Su, Wei and Xu \cite{SWX}, who
independently obtained the same existence and nonexistence
thresholds for \eqref{eq:main}.
The approaches differ substantially.
In the subcritical case, we derive a directional first variation
inequality (Lemma~\ref{lem:first-variation}) by combining
one-dimensional stretching with continuous Steiner symmetrization.
Averaging this inequality over all directions yields the key
energy estimate directly from the weak formulation, without using an integral representation.
At the critical exponent, Su, Wei and Xu develop two moving
spheres arguments according to whether $s<1/2$ or $s\ge1/2$.
Our proof treats the entire range $0<s<1$ in a unified way.
A key ingredient is a multiscale packing argument that,
together with Kelvin comparison and a Pohozaev identity on balls,
allows us to control the nonlinear energy by the volume of
a fixed superlevel set.
We also give a different construction of bounded radial
solutions with prescribed central value for $q\ge q_1$.

\subsection*{Proof of nonexistence}

Write $B_r(z)$ for the ball of radius $r$ centered at $z$, and
$B_r=B_r(0)$. For $R\ge1$, set
\[
 \gamma=\frac{2s}{q-1},\qquad v_R(x)=R^\gamma u(Rx),\qquad
 \delta_R=R^{2s-2}.
\]
Write $L_\delta=-\delta\Delta+(-\Delta)^s$. Since
$\gamma q=\gamma+2s$, the rescaled equation is $L_{\delta_R}v_R=v_R^q$.

\smallskip\noindent\emph{The subcritical case.}
Suppose $1<q<q_s$. Testing with a cutoff gives
$\int_{B_R}u^q\le CR^{n-q\gamma}$. The right-hand side still grows
with $R$ when $q>n/(n-2s)$. Our aim is to gain one power of $u$,
since $n-(q+1)\gamma<0$ throughout the subcritical range.
Equivalently, we seek a bound for $\int_{B_1}v_R^{q+1}$ uniform as
$\delta_R\to0$. In Sections~\ref{sec:prelim} and~\ref{pr:section}
we obtain this bound directly from the weak formulation,
\emph{without using a Green representation} or assuming that $u$
has finite energy.

Write $v=v_R$, $\delta=\delta_R$ and $F(r)=\int_{B_r}v^{q+1}$.
We truncate the source to $g_r=v^q\mathbf1_{B_r}$ and define $z_r$
by minimizing over $\mathcal E_s$
\[
 w\longmapsto\frac12 E_\delta(w)-\int g_rw,\qquad
 E_\delta(w)=\delta\int|\nabla w|^2+\int|(-\Delta)^{s/2}w|^2 .
\]
Thus $z_r$ has finite energy and comparison gives $0\le z_r\le v$.
For a cutoff $\psi$ equal to one on $B_r$, minimality gives
\[
 2F(r)\le E_\delta(\psi v)+E_\delta(z_r).
\]
Testing the equation with $\psi^2v$ bounds the first energy by
$\int\psi^2v^{q+1}$ with coefficient one, up to the cutoff errors
in \eqref{eq:energy_estimate}.

To estimate the second energy, we adapt the directional variation
of \cite{wang2026liouvilletheoremsubcriticallaneemden}.
We stretch both $g_r$ and $z_r$ along lines parallel to a unit
vector $e$ and then apply continuous Steiner symmetrization in the
same direction. For a stretch by a factor $b>1$ and a symmetrization
at time $\log b$, the source increment is nonnegative and its
integral on each line is $b-1$ times the original mass on that line.
The sign permits us to replace $z_r$ by its upper bound $v$ when
estimating the first variation. Averaging over $e$ gives
\[
 \frac{n+2s}{2n}E_\delta(z_r)
 \le\frac q{q+1}F(r)+J(r).
\]
The error $J(r)$ comes from the ends of the chords of $B_r$.
As $r$ varies, these endpoints sweep out the chords of a larger
ball $B_t$. This gives the integral estimate
\eqref{eq:J_integral_estimate} for $J$.

The strict inequality $q/(q+1)<(n+2s)/(2n)$ is decisive. After
substitution, the coefficient of $F(r)$ on the left is
$2-\frac{2n}{n+2s}\frac q{q+1}>1$, whereas the cutoff estimate
has coefficient one. This leaves room to absorb the errors.
Averaging in $r$ and using \eqref{eq:mass_growth} gives
\[
 F(\rho)\le\mu F(t)+C(t-\rho)^{-M},\qquad
 1\le\rho<t<5/4,\quad 0<\mu<1,
\]
where $\mu,M$ and $C$ are independent of $\delta$. Iteration gives
$F(1)\le C$. Returning to the original scale, we obtain
\[
 \int_{B_R}u^{q+1}\le C R^{n-\gamma(q+1)}\longrightarrow0
 \qquad\text{as }R\to\infty,
\]
which proves subcritical nonexistence.

\smallskip\noindent\emph{The critical case.}
At $q=q_s$ we have $q/(q+1)=(n+2s)/(2n)$, so the preceding
iteration no longer gives a contraction. We retain the local
Dirichlet term in the averaged first variation. In
Section~\ref{sec:compactness} we use the Green representation to
pass from $z_r$ to $v$ and to estimate the nonnegative quantity
$Q[v]$ defined in \eqref{pr:Qt}. On the original scale,
\eqref{pr:coercivity-bound} gives
\[
 \int_{B_R}|\nabla u|^2+Q[v_R]
 \le C\left(1+\int_{B_{2R}}u^{q+1}\right)^{1-1/n}.
\]
Put $a=(n-2s)/2$, so that
$\gamma=a$ and $a(q+1)=n$. Fix a sufficiently small $\tau>0$ with
$u(0)>2\tau$ and
write $M(R)=|B_R\cap\{u>\tau\}|$. The source bound
$\int_{B_L(z)}u^q\le CL^a$ is uniform in $z$ for $L\ge1$. Since $a<n$,
on at least half of every ball of a fixed large radius we have
$u\le\tau/2$. Pairing these low values with each point of
$B_{R/2}\cap\{u>\tau\}$ gives the lower bound $Q[v_R]\ge c M(R/2)$ by
\eqref{ct:core-cost-eq}. We therefore need to bound
$\int_{B_{2R}}u^{q+1}$ in terms of $M$.

Two properties of a putative critical solution give this bound.
First, Section~\ref{sec:kelvin} proves that a sufficiently small
value $u(x)$ more than doubles within distance $Cu(x)^{-1/a}$.
Failure would produce a fractional bubble as a limit. Its
Laplacian remains negative at the first zero of its dilation
derivative, a configuration that Kelvin comparison excludes for the
mixed equation. Iterating the doubling estimate gives
\[
 u(x)\le C\bigl(1+\dist(x,\{u\ge2\tau\})\bigr)^{-a}.
\]
Second, Section~\ref{sec:pohozaev} excludes finite gradient energy.
Indeed, under critical rescaling the local term in the ball
Pohozaev identity is exactly
\[
 \delta_R\int_{B_r}|\nabla v_R|^2=\int_{B_{Rr}}|\nabla u|^2.
\]
A finite positive limit of these energies would give a singular
fractional solution whose Pohozaev flux is bounded below by a
positive constant at every radius. The singular solution is radial
by \cite{CLOsing}. For a radial solution the integral equation gives
$\inf_{r>0}P_w(r)\le0$, where $P_w(r)$ is the flux of the limiting
solution $w$ across $\partial B_r$. This rules out finite gradient energy. This argument
also applies to the periodic profiles of \cite{DDGW}. For the local
analysis of isolated singularities see \cite{CJSX}.

To see how the two properties are used together, consider an annulus
centered at a point where $u\ge2\tau$. If the annulus contains no
such point and has a large ratio of outer to inner radius, the
distance estimate gives critical decay on an intermediate annulus.
The ball identity then bounds the gradient energy inside it. Gaps of
arbitrarily large relative width would give a positive translated
limit of finite gradient energy. Their exclusion lets us count
disjoint balls centered on $\{u\ge2\tau\}$ at a sequence of scales.
Section~\ref{ct:section} uses this count to show
\[
 M(R)\longrightarrow\infty,\qquad
 \int_{B_R}u^{q+1}\le C M(4R).
\]
The dilation estimate now gives
$M(R/2)\le C(1+M(8R))^{1-1/n}$ for all sufficiently large $R$.
Since $M(R)\le C_\tau R^a$ by the source bound, iteration makes
$M$ bounded. This proves the critical case.

\smallskip\noindent\emph{Notation.}
Integrals without a domain are over $\R^n$, or over $\R^n\times\R^n$
for a double integral in $x,y$. We write $b_+=\max\{b,0\}$. For
nonnegative functions $F,G$, the notation $F\asymp G$ means
$cG\le F\le CG$ for positive constants $c,C$. Constants may depend
on $n,s,q$. Further dependence is specified when needed. We fix a radial function $\eta\in C_c^\infty(B_{2})$ with $0\leq\eta\leq1$ and $\eta=1$ on $B_1$.

\section{Decay of integral averages and energy comparison}\label{sec:prelim}
Throughout this section $0<\delta\le1$, $q>1$ and
$\gamma=2s/(q-1)$. We consider nonnegative weak solutions
$v\in H^1_{\rm loc}(\R^n)\cap L_{2s}$ of $L_\delta v=v^q$ in $\R^n$.
The constants in the estimates below are independent of $\delta$.
Write $\mathcal X^s=\mathcal E_s$ for the space in \eqref{eq:energy-space}.
For fixed $\delta>0$ it is a Hilbert space with inner product
\[
 B_\delta(u,w)=\delta\int\nabla u\cdot\nabla w
       +\int(-\Delta)^{s/2}u\,(-\Delta)^{s/2}w.
\]
We write $E_\delta(w)=B_\delta(w,w)=\delta\int|\nabla w|^2+[w]_{H^s}^2$,
where $[w]_{H^s}^2$ denotes the fractional energy in
\eqref{eq:gagliardo}.

\begin{lemma}\label{lem:weak-mass}
For every $R\ge1$,
\begin{equation}\label{eq:mass_growth}
 \int_{B_R}v^q\le CR^{n-q\gamma},\qquad
 \int_{B_R}v\le CR^{n-\gamma}.
\end{equation}
Moreover,
\begin{equation}\label{eq:tail_decay}
 \int_{\R^n\setminus B_R}\frac{v(y)}{|y|^{n+2s}}\dd y
       \le CR^{-\gamma-2s}.
\end{equation}
The same estimates hold for nonnegative weak supersolutions.
\end{lemma}
\begin{proof}
We follow \cite[Section~3]{GLX}. Let $\eta_R(x)=\eta(x/R)$ and
choose an integer $k\ge q/(q-1)$, so that $k-1\ge k/q$.
By convexity of the power function,
\[
 -\Delta(\eta_R^k)\le k\eta_R^{k-1}(-\Delta\eta_R),\qquad
 (-\Delta)^s(\eta_R^k)\le k\eta_R^{k-1}(-\Delta)^s\eta_R.
\]
Indeed, the second inequality follows by integrating
$a^k-b^k\le k a^{k-1}(a-b)$ with $a=\eta_R(x)$ and $b=\eta_R(y)$
in the principal value integral. Since
$\delta R^{-2}+R^{-2s}\le2R^{-2s}$, testing with $\eta_R^k$ gives
\[
 I_R:=\int v^q\eta_R^k\le\int v L_\delta(\eta_R^k)
 \le CR^{-2s}\int_{B_{2R}}v\eta_R^{k/q}
 \le CR^{-2s}|B_{2R}|^{1-1/q} I_R^{1/q}.
\]
This gives the first bound in \eqref{eq:mass_growth} and H\"older's
inequality gives the second. Summing over dyadic annuli, we obtain
\[
 \int_{B_R^c}\frac{v(y)}{|y|^{n+2s}}\dd y
 \le C\sum_{j=0}^\infty
 \frac{(2^{j+1}R)^{n-\gamma}}{(2^jR)^{n+2s}}
 \le CR^{-\gamma-2s}.\qedhere
\]
\end{proof}

In the next estimate the coefficient of $\int\psi^2v^{q+1}$ is
exactly one. We keep the contribution from outside $B_t$ separate.

\begin{lemma}\label{lem:cutoff}
Suppose $v\in L^{q+1}_{\rm loc}(\R^n)$, $1\le t\le2$ and $0<d<1$.
Let $\psi\in C_c^\infty(B_{t-d/4})$ satisfy $0\le\psi\le1$ and
$|\nabla\psi|\le C_0/d$, with $C_0$ fixed. Then
\begin{equation}\label{eq:energy_estimate}
 E_\delta(\psi v)\le\int\psi^2v^{q+1}\dd x
   +C(\delta d^{-2}+d^{-2s})\int_{B_t}v^2\dd x+Cd^{-n-2s}.
\end{equation}
\end{lemma}
\begin{proof}
We test the equation with $\psi^2v$. This test is admissible by
mollification in $H^1$ and $L^{q+1}$ with support in $B_t$.
For the fractional pairing, convergence on $B_{2t}\times B_{2t}$
follows from local $H^1$ convergence, and the remaining part is
controlled by $v\in L_{2s}$. Using
\[
 \nabla v\cdot\nabla(\psi^2v)=|\nabla(\psi v)|^2-v^2|\nabla\psi|^2
\]
and $(a-b)(\alpha^2a-\beta^2b)=(\alpha a-\beta b)^2-ab(\alpha-\beta)^2$,
we find
\[
 E_\delta(\psi v)-\int\psi^2v^{q+1}
 =\delta\int v^2|\nabla\psi|^2+
 \frac{c_{n,s}}{2}\iint
 \frac{v(x)v(y)|\psi(x)-\psi(y)|^2}{|x-y|^{n+2s}}\dd x\dd y.
\]
The first term is bounded by $C\delta d^{-2}\int_{B_t}v^2$.
On $B_t\times B_t$, use $2v(x)v(y)\le v(x)^2+v(y)^2$ and symmetry.
The contribution is at most $Cd^{-2s}\int_{B_t}v^2$, since
\[
 \int_{B_t}\frac{|\psi(x)-\psi(y)|^2}{|x-y|^{n+2s}}\dd y
 \le\int_{\R^n}\frac{\min\{1,C_0^2d^{-2}|h|^2\}}{|h|^{n+2s}}\dd h
 \le Cd^{-2s}.
\]
The integrand vanishes on $B_t^c\times B_t^c$. In the two remaining
regions we may take $x\in\operatorname{supp}\psi$ and $|y|\ge t$ by
symmetry. Then $|x-y|\ge d|y|/(4t)$. Hence their total contribution is
\begin{align*}
 c_{n,s}\int_{B_t}\psi(x)^2v(x)
      \int_{B_t^c}\frac{v(y)}{|x-y|^{n+2s}}\dd y\dd x
 &\le Cd^{-n-2s}\int_{B_t}v(x)\dd x
                   \int_{B_t^c}\frac{v(y)}{|y|^{n+2s}}\dd y\\
 &\le Cd^{-n-2s}
\end{align*}
by \eqref{eq:mass_growth} and \eqref{eq:tail_decay}. Adding the three
bounds proves \eqref{eq:energy_estimate}.
\end{proof}

	If $g\in L^p(\R^n)$ for some $\dfrac{2n}{n+2}\leq p\leq\dfrac{2n}{n+2s}$, by Sobolev embedding, the functional $w\mapsto\int gw$ is continuous on $\mathcal{X}^s$. The functional
	$$\mathcal{X}^s\ni w\mapsto\frac{1}{2}E_\delta(w)-\int gw$$
	is coercive, lower semi-continuous and strictly convex on the Hilbert space $\mathcal{X}^s$, hence admits a unique minimizer $z_g$, satisfying $L_\delta z_g=g$. Testing the equation by $z_g$, we obtain
	$$E_\delta(z_g)=\int gz_g.$$
	We denote by $H_\delta(g)$ this common value. By minimality of $z_g$, for any $w\in\mathcal X^s$, we have
	$$\dfrac{1}{2}E_\delta(z_g)-\int gz_g\leq\frac{1}{2}E_\delta(w)-\int gw,$$
	hence
	\begin{equation}\label{eq:energy_minimizer}
		\int gw\leq\frac{1}{2}E_\delta(w)+\frac{1}{2}E_\delta(z_g),\quad\forall w\in\mathcal X^s.
	\end{equation}
	
For a continuous nonnegative weak solution, or more generally a
continuous nonnegative weak supersolution, put
\[
 g_r=v^q\mathbf1_{B_r},\qquad z_r=z_{g_r},\qquad
 F(r)=\int_{B_r}v^{q+1}.
\]
We include supersolutions here because we shall apply the comparison
to mollifications of a weak solution in Section~\ref{pr:section}.

\begin{lemma}\label{z_r_property}
We have $z_r\in C_0(\R^n)$, $0\le z_r\le v$ and $H_\delta(g_r)\le F(r)$.
If $\psi\in C^\infty_c(\R^n)$ equals one on $B_r$, then
\begin{equation}\label{eq:F(r)_variation_bound}
 2F(r)\le E_\delta(\psi v)+E_\delta(z_r).
\end{equation}
\end{lemma}
\begin{proof}
For $j>r$ let $z^{(j)}\in H^1_0(B_j)$ solve
$B_\delta(z^{(j)},\varphi)=\int g_r\varphi$ for all
$\varphi\in H^1_0(B_j)$, with zero extension outside $B_j$.
Writing $a_-=\max\{-a,0\}$, we have
$(a-b)(a_--b_-)\le-|a_--b_-|^2$. Thus
\[
 0\le\int g_r(z^{(j)})_-
 =B_\delta(z^{(j)},(z^{(j)})_-)
 \le-E_\delta((z^{(j)})_-),
\]
which proves $z^{(j)}\ge0$. For $w=z^{(j)}-v$ we have
$w_+\in H^1_0(B_j)$. Using
$(a-b)(a_+-b_+)\ge|a_+-b_+|^2$ and testing the supersolution
inequality with $w_+$ gives
\[
 E_\delta(w_+)\le B_\delta(z^{(j)},w_+)-B_\delta(v,w_+)
 \le\int(g_r-v^q)w_+\le0.
\]
Here the pairing with $v$ is understood in the weak formulation.
Hence $z^{(j)}\le v$. Since $z^{(j)}$ is the $B_\delta$-orthogonal
projection of $z_r$ onto $H^1_0(B_j)$, density of $C_c^\infty$
gives $E_\delta(z^{(j)}-z_r)\to0$. Passing to an almost everywhere
convergent subsequence yields $0\le z_r\le v$. Consequently
$H_\delta(g_r)=\int_{B_r}v^qz_r\le F(r)$. Taking $w=\psi v$
in \eqref{eq:energy_minimizer} proves \eqref{eq:F(r)_variation_bound}.

We give a variational proof of the continuity needed in the first
variation. Let $z=z_g$ for any bounded, compactly supported $g$,
and put $P=2n/(n-2s)$. For $h\in\R^n$ set $u_h=z(\cdot+h)-z$.
Testing the difference equation with $(u_h-k)_+$, $k>0$, and
using the fractional Sobolev inequality gives, with $A_k=\{u_h>k\}$,
\[
 \|(u_h-k)_+\|_P^2
 \le C E_\delta((u_h-k)_+)
 \le C\|g\|_\infty |A_k|^{1-1/P}\|(u_h-k)_+\|_P .
\]
The truncation is admissible by the Lipschitz property of the
positive part. Thus for $\ell>k$,
\[
 |A_\ell|\le
 \left(\frac{C\|g\|_\infty}{\ell-k}\right)^P |A_k|^{P-1}.
\]
Fix $\varepsilon>0$ and take $k_j=\varepsilon(2-2^{-j})$.
Then $Y_j=|A_{k_j}|$ satisfies $Y_{j+1}\le C_\varepsilon 2^{jP}Y_j^{P-1}$.
Since $z\in L^P$, $Y_0\le\varepsilon^{-P}\|u_h\|_P^P\to0$ as $h\to0$.
With $b=2^{P/(P-2)}$, induction gives $Y_j\le Y_0 b^{-j}$
whenever $C_\varepsilon bY_0^{P-2}\le1$. Hence $u_h\le2\varepsilon$
almost everywhere for small $|h|$. Applying the same argument to
$-u_h$ proves $\|z(\cdot+h)-z\|_\infty\to0$. The mollifications
of $z$ belong to $C_0(\R^n)$ since $z\in L^P$, and converge uniformly
in the essential supremum norm to $z$. This gives the asserted
representative for $g=g_r$.
\end{proof}

\section{A local integral estimate}\label{pr:section}
	
	For $\frac{n}{n-2s}<q<\frac{n+2s}{n-2s}$, the upper bound of $\int_{B_r}u^q$ in \eqref{eq:mass_growth} (with $\delta=1$) increases in $r$. Roughly speaking, in the sense of integral average, $u(x)$ admits an upper bound $C|x|^{-\gamma}$. We now estimate $\int_{B_r}u^{q+1}$︁, obeying the same decay, while it yields an upper bound that goes to zero as $r\to\infty$ for $1<q<2_s^*-1$: 
	$$\int_{B_R}u^{q+1}\leq CR^{n-(q+1)\gamma},~C=C_{n,s,q}.$$
	By rescaling $v_R(x)=R^\gamma u(Rx),\,\delta_R=R^{2s-2}$ and $L_\delta=-\delta\Delta+(-\Delta)^s$ , $v$ satisfies $L_{\delta_R}v_R=v_R^q$. It suffices to prove the following.
	\begin{proposition}\label{prop:F(1)<C}
		Let $0<\delta\leq1,\,1<q<\frac{n+2s}{n-2s}$ and $0\leq v\in H^1_{\rm loc}(\R^n)\cap L_{2s}$ satisfy $L_\delta v=v^q$ weakly in $\R^n$, then
		$$\int_{B_1}v^{q+1}\leq C_{n,s,q}.$$
	\end{proposition}
	
	For this purpose, we apply \eqref{eq:F(r)_variation_bound}, in which \eqref{eq:energy_estimate} controls $E_\delta(\psi v)$. To estimate $E_\delta(z_r)$, we apply the continuous Steiner symmetrization to the source and its potential in any direction. Then we average the directions to derive an upper bound in terms of $L^q$ mass on balls.
	
\subsection{Variation in one direction}
	We first fix a unit vector $e$ and write $x=y+te$, where $t=x\cdot e$ and $y=x-te\in e^\perp$. We keep $y$ fixed and identify the line $y+\R e$ with $\R$, with $y\in e^\perp$ corresponding to the coordinate $t=0$.
	
	We recall Brock's continuous Steiner symmetrization \cite{Brock,Brock00}, deforming a bounded open set $U$ continuously to its symmetrization $U_\tau$ along time $\tau$, with the following properties:
	\begin{itemize}
		\item Equimeasurability: $|U_\tau|=|U|$;
		\item Monotonicity: $V\subset U\implies V_\tau\subset U_\tau$;
		\item Semi-group in parameter: $U_{\tau+\tau'}=(U_\tau)_{\tau'}$.
	\end{itemize}
	As a brief introduction, we begin with a bounded open interval of midpoint $c$ and half-length $b$. At time $\tau>0$, it moves according to
	\begin{equation}\label{Steiner_interval}
	(c-b,c+b)\quad\longmapsto\quad(c-b,c+b)_\tau=(\mathrm{e}^{-\tau}c-b,\mathrm{e}^{-\tau}c+b).
	\end{equation}
	If $U=\bigcup\limits_{j=1}^k(c_j-b_j,c_j+b_j)$ where each two intervals have positive distance, each interval moves by \eqref{Steiner_interval} when $$\tau<\tau_1:=\min\left\{\log\frac{|c_i-c_j|}{b_i+b_j}:1\leq i<j\leq k\right\}$$
	and $U_\tau=\bigcup\limits_{j=1}^k(c_j-b_j,c_j+b_j)_\tau$. At time $\tau_1$, whenever two intervals meet, they form a single interval of their combined length. We identify sets that differ by a null set. Thus $U_{\tau_1}$ is again a finite union of open intervals with positive distances. The iteration of the process stops in finite steps and results in an interval moving to the usual Steiner symmetrization $U_\infty$. For an arbitrary bounded open $U$, we write $U=\bigcup\limits_{j=1}^\infty U_j$, where each $U_j$ is a union of apart open intervals and $U_j\subset U_{j+1}$. Then $U_\tau=\bigcup\limits_{j=1}^\infty(U_j)_\tau$, again an increasing union of open subsets with finite components.
	
	Next, we introduce the continuous Steiner symmetrization of a function $g\ge0$ such that $\{g>\ell\}$ is bounded and open for each $\ell>0$. On the line through $y$ let
	$$U_\ell(y)=\{t\in\R:g(y+te)>\ell\},\quad g(y+te)=\int_0^\infty\mathbf1_{U_\ell(y)}(t)\,d\ell.$$
	The rearranged function $g_\tau$ is supposed to have $(U_\ell(y))_\tau$ as its section above height $\ell$ \cite[(2.7)]{Brock16}. Since the symmetrization preserves inclusion, $(U_\ell(y))_\tau\subset(U_k(y))_\tau$ if $\ell>k$. They determine the value of $g_\tau$ through
	\begin{equation}\label{superlevelset}
		g_\tau(y+te)=\int_0^\infty \mathbf1_{(U_\ell(y))_\tau}(t)\,d\ell.
	\end{equation}
	
	We shall apply the variational inequality \eqref{eq:F(r)_variation_bound} after rearranging $g_r$ and $z_r$ in direction $e$. The following lemma provides the two estimates we need.
	\begin{lemma}\label{symmetrization_comparison}
		Let $g\ge0$ be bounded with compact support and open positive superlevel sets, and let $z\in\mathcal X^s\cap C_0(\R^n)$ be nonnegative. Under continuous Steiner symmetrization in direction $e$, $z_\tau\in \mathcal X^s$ and
		$$\int g_\tau z_\tau\ge\int gz,\qquad E_\delta(z_\tau)\le E_\delta(z).$$
	\end{lemma}
	\begin{proof}
		For $\epsilon>0$, since $z\in C_0(\R^n)$, the function $(z-\epsilon)_+$ is bounded and compactly supported. Its rearrangement is $(z_\tau-\epsilon)_+$ by \eqref{superlevelset}. Since $g,(z-\epsilon)_+\in L^2(\R^n)$, Brock's Hardy--Littlewood inequality \cite[(2.13)]{Brock16} implies
		\[  \int g_\tau(z_\tau-\epsilon)_+\ge\int g(z-\epsilon)_+ . \]
		By the continuous P\'olya–Szeg\"o inequality (see \cite{Brock00}),
		\[\int_{\{z_\tau>\epsilon\}}|\nabla z_\tau|^2=\int\big|\nabla\big(((z-\epsilon)_+)_\tau\big)\big|^2\leq\int|\nabla((z-\epsilon)_+)|^2=\int_{\{z>\epsilon\}}|\nabla z|^2. \]
		Letting $\epsilon\downarrow0$ derives the first inequality and $[z_\tau]_{H^1}\leq[z]_{H^1}$ by monotone convergence theorem.
		
		Next, we prove that $[z_\tau]_{H^s}\le[z]_{H^s}$. We use the sliding-interval argument of Brascamp, Lieb and Luttinger \cite{BLL}, as presented in the proof of \cite[Theorem~4.1, pp.~33--34]{Burchard}. For bounded open sets $U,V\subset\R$ and $d>0$, it states
		\begin{equation}\label{interval_ineq}
			\int_{U_\tau}\int_{V_\tau}\mathbf1_{\{|r-s|<d\}}\,ds\,dr\ge\int_U\int_V\mathbf1_{\{|r-s|<d\}}\,ds\,dr .
		\end{equation}
		For $\varepsilon>0$, set
		$$  K_\varepsilon(h)=(\varepsilon^2+|h|^2)^{-(n+2s)/2}. $$
		Write $A_\lambda=\{z>\lambda\}$, the superlevel set of $z$, so that $(A_\lambda)_\tau=\{z_\tau>\lambda\}$. To apply \eqref{interval_ineq}, write $x=\xi+re$ and $y=\eta+se$, with $\xi,\eta\in e^\perp$. Fixing $\xi,\eta$, whenever $\alpha>0$ is small enough, for $r,s\in\R$ we have
		$$ K_\varepsilon(x-y)>\alpha\quad\Longleftrightarrow\quad(r-s)^2<\alpha^{-2/(n+2s)}-\varepsilon^2-|\xi-\eta|^2. $$
		This is precisely a condition of the form $|r-s|<d$. Set $U:=\{r:\xi+re\in A_\lambda\}$ and $V:=\{s:\eta+se\in A_t\}$. Applying \eqref{interval_ineq} to the level set of $K_\varepsilon(x-y)$ at $\alpha$ and integrating in $\alpha$, by $K_\varepsilon=\int_0^\infty\mathbf1_{\{K_\varepsilon>\alpha\}}\dd\alpha$, we obtain
		$$\int_{U_\tau}\int_{V_\tau}K_\varepsilon(x-y)\dd s\dd r\geq\int_U\int_VK_\varepsilon(x-y)\dd s\dd r.$$
		Then integrating in $\xi,\eta$, we obtain, for $\lambda>t>0$,
		$$ \iint_{(A_\lambda)_\tau\times(A_t)_\tau}K_\varepsilon(x-y)\dd x\dd y
		\ge
		\iint_{A_\lambda\times A_t}K_\varepsilon(x-y)\dd x\dd y . $$
		If we integrate the same integrand on $A_\lambda\times\R^n$, both integrals equal
		$|A_\lambda|\|K_\varepsilon\|_1$, since
		$|(A_\lambda)_\tau|=|A_\lambda|$. This quantity is finite because
		$z\in C_0(\R^n)$, $\lambda>0$, and $K_\varepsilon\in L^1(\R^n)$.
		Subtracting from this common value gives
		$$ \iint_{\{z_\tau(x)>\lambda,\,z_\tau(y)\le t\}}K_\varepsilon(x-y)\dd x\dd y\le\iint_{\{z(x)>\lambda,\,z(y)\le t\}}K_\varepsilon(x-y)\dd x\dd y . $$
		To recover the $\dot H^s$ energy, integrate this inequality over $0<t<\lambda$. If $z_\tau(y)<z_\tau(x)$, the integral in $(t,\lambda)$ on the left-hand side is equal to
		$$\int_{z_\tau(y)}^{z_\tau(x)}\int_{z_\tau(y)}^\lambda\dd t\dd\lambda=\int_{z_\tau(y)}^{z_\tau(x)}(\lambda-z_\tau(y))\dd\lambda=\frac{1}{2}\bigl(z_\tau(x)-z_\tau(y)\bigr)^2. $$
		Otherwise it vanishes. Similarly, the integral in $(t,\lambda)$ on the right-hand side is $\dfrac{1}{2}\bigl(z(x)-z(y)\bigr)_+^2$. Thus, Tonelli's theorem yields
		$$ \iint K_\varepsilon(x-y)(z_\tau(x)-z_\tau(y))_+^2\dd x\dd y\le\iint K_\varepsilon(x-y)(z(x)-z(y))_+^2\dd x\dd y . $$
		Since $K_\varepsilon(x-y)=K_\varepsilon(y-x)$, we interchange $x$ and $y$ and add the two inequalities to obtain
		$$ \iint K_\varepsilon(x-y)|z_\tau(x)-z_\tau(y)|^2\dd x\dd y\le\iint K_\varepsilon(x-y)|z(x)-z(y)|^2\dd x\dd y . $$
		For $x\ne y$, $K_\varepsilon(x-y)\uparrow |x-y|^{-n-2s}$ as $\varepsilon\downarrow0$. Monotone convergence yields $[z_\tau]_{H^s}\le [z]_{H^s}$. Finally, equimeasurability gives $\|z_\tau\|_{2_s^*}=\|z\|_{2_s^*}<\infty$. Together with the energy bound, this yields $z_\tau\in\dot H^s(\R^n)$.
	\end{proof}
\subsection{The first variation in one dimension}
	In the following, we first stretch each line by $A_a(y+te)=y+ate$, with $a=\mathrm{e}^\tau\ge1$, then apply the continuous Steiner symmetrization. We denote the image of $U$ by $U^a$. The choice $a=\mathrm{e}^\tau$ gives $\mathrm{e}^{-\tau}ac=c$, so a single interval $(c-b,c+b)$ deforms to $(c-ab,c+ab)\supset(c-b,c+b)$. If $U$ is a bounded open set, for each component interval $I$ of $U$, $I\subset I^a$ and $aI\subset aU$ imply $I^a\subset U^a$. Taking the union over $I$ yields
	\begin{equation}\label{U_to_Ua}
	U\subset U^a,\qquad |U^a\setminus U|=|U^a|-|U|=|aU|-|U|=(a-1)|U|.
	\end{equation}
	
Let $g\ge0$ be bounded, vanish outside $B_R$, and have open positive
superlevel sets. Define $G_{\tau,e}=(g\circ A_{1/a})_\tau$.
On each line $y+\R e$, the section of $\{G_{\tau,e}>\ell\}$ is
$U_\ell(y)^a$ up to a null set. By \eqref{U_to_Ua},
$G_{\tau,e}\ge g$ almost everywhere, and integration in $\ell$ gives
\begin{equation}\label{dir:linegain}
 \int_{\R}(G_{\tau,e}-g)(y+te)\dd t
 =\int_0^\infty |U_\ell(y)^a\setminus U_\ell(y)|\dd\ell
 =(a-1)\int_{\R}g(y+te)\dd t.
\end{equation}
Integrating also in $y\in e^\perp$, we obtain
\begin{equation}\label{dir:gain}
 G_{\tau,e}\ge g\quad\text{a.e.},\qquad
 \int_{\R^n}(G_{\tau,e}-g)=(a-1)\int_{\R^n}g.
\end{equation}
The chords of $A_aB_R$ parallel to $e$ are centered at $e^\perp$
and are therefore fixed by the symmetrization. By inclusion,
$G_{\tau,e}$ vanishes outside $A_aB_R\subset B_{aR}$.

\begin{lemma}\label{lem:first-variation}
For $g$ as above, set $z=z_g$. For every $e\in\mathbb S^{n-1}$,
with $a=\mathrm e^\tau$,
\begin{equation}\label{eq:variantion_inquality}
 \begin{aligned}
 &\frac{\delta}{2}\int|\nabla z|^2+\delta\int|\partial_e z|^2
 +\frac{(n+2s)c_{n,s}}{4}\iint
 \frac{|z(x)-z(y)|^2}{|x-y|^{n+2s}}
 \frac{|e\cdot(x-y)|^2}{|x-y|^2}\dd x\dd y\\
 &\hspace{18mm}\le
 \liminf_{a\downarrow1}\frac{1}{a-1}
 \int_{\R^n}(G_{\tau,e}-g)z\dd x .
 \end{aligned}
\end{equation}
\end{lemma}
\begin{proof}
Put $Z_a=z\circ A_{1/a}$ and $Z_{\tau,e}=(Z_a)_\tau$.
The negative part test gives $z\ge0$, and the last part of the proof
of Lemma~\ref{z_r_property} gives $z\in C_0(\R^n)$.
Since $|A_a h|\ge|h|$ for $a\ge1$, a change of variables gives
$Z_a\in\mathcal X^s$. By Lemma~\ref{symmetrization_comparison},
\[
 E_\delta(Z_{\tau,e})\le E_\delta(Z_a),\qquad
 \int G_{\tau,e}Z_{\tau,e}\ge\int(g\circ A_{1/a})Z_a
 =a\int gz=a E_\delta(z).
\]
On the other hand, \eqref{eq:energy_minimizer} gives
\[
 \int gZ_{\tau,e}\le\frac{E_\delta(z)+E_\delta(Z_{\tau,e})}2
 \le E_\delta(z)+\frac{E_\delta(Z_a)-E_\delta(z)}2 .
\]
Subtracting and dividing by $a-1$ yields
\begin{equation}\label{eq:lem.1}
 \frac{1}{a-1}\int(G_{\tau,e}-g)Z_{\tau,e}
 \ge E_\delta(z)-\frac{E_\delta(Z_a)-E_\delta(z)}{2(a-1)}.
\end{equation}

We may replace $Z_{\tau,e}$ by $z$ on the left of \eqref{eq:lem.1} with an $o(1)$ loss.
Indeed, $(aU)_\tau=a(U_\tau)$ on each line, so that
$Z_{\tau,e}=z_\tau\circ A_{1/a}$ almost everywhere. For $1<a\le2$ and
$x\in B_{aR}$, $|A_{1/a}x-x|\le(a-1)R$. Hence
\[
 \|Z_{\tau,e}-z\|_{L^\infty(B_{aR})}
 \le\|z_\tau-z\|_{L^\infty(\R^n)}
 +\sup_{\substack{x,x'\in B_{2R}\\ |x-x'|\le(a-1)R}}
       |z(x)-z(x')|\longrightarrow0 .
\]
The first term tends to zero by \cite[Lemma~4.4]{Brock00} and
the second by uniform continuity. The subtraction in
\eqref{eq:lem.1} is essential here. By \eqref{dir:gain},
\[
 \frac1{a-1}\left|\int(G_{\tau,e}-g)(Z_{\tau,e}-z)\right|
 \le \|Z_{\tau,e}-z\|_{L^\infty(B_{aR})}\int g=o(1).
\]

To compute the limit on the right of \eqref{eq:lem.1}, put
$\theta=e\cdot(x-y)/|x-y|$. Changing variables by $A_a$ gives
\begin{align*}
 \int|\nabla Z_a|^2
 &=a\int\bigl(|\nabla z|^2+(a^{-2}-1)|\partial_e z|^2\bigr),\\
 [Z_a]_{H^s}^2
 &=\frac{c_{n,s}}2\iint\frac{|z(x)-z(y)|^2}{|x-y|^{n+2s}}
       \frac{a^2}{(1+(a^2-1)\theta^2)^{(n+2s)/2}}\dd x\dd y .
\end{align*}
The derivative of the last factor is bounded uniformly for
$1\le a\le2$ and $|\theta|\le1$. Dominated convergence yields
\begin{align*}
 \left.\frac{\dd}{\dd a}E_\delta(Z_a)\right|_{a=1}
 &=\delta\int\bigl(|\nabla z|^2-2|\partial_e z|^2\bigr)\\
 &\quad+\frac{c_{n,s}}2\iint\frac{|z(x)-z(y)|^2}{|x-y|^{n+2s}}
       \bigl(2-(n+2s)\theta^2\bigr)\dd x\dd y.
\end{align*}
Inserting this derivative into \eqref{eq:lem.1} and taking the lower
limit as $a\downarrow1$ proves \eqref{eq:variantion_inquality}.
\end{proof}

Averaging the left-hand side of \eqref{eq:variantion_inquality} over
$e\in\mathbb S^{n-1}$ and using
$\operatorname{Ave}_e |e\cdot\xi|^2=|\xi|^2/n$ gives
\[
 \frac{n+2}{2n}\delta\int|\nabla z|^2
 +\frac{n+2s}{2n}[z]_{H^s}^2\ge\frac{n+2s}{2n}E_\delta(z).
\]
For $g=g_r$ the sets $B_r\cap\{v^q>\ell\}$ are open for $\ell>0$
when $v$ is continuous. Thus \eqref{eq:variantion_inquality} applies
even if $g_r$ has a jump at $\partial B_r$.

\begin{lemma}\label{lem:chord}
Let $v\in H^1_{\rm loc}(\R^n)\cap L_{2s}$ be a continuous nonnegative
weak supersolution of $L_\delta v=v^q$. There is a nonnegative
measurable function $J$ such that
\begin{equation}\label{eq:average_estimate_J}
 \frac{n+2s}{2n}E_\delta(z_r)\le\frac{q}{q+1}F(r)+J(r),
\end{equation}
and for $1\le t\le2$, $0<\ell<t$ and $0<\lambda<1$,
\begin{equation}\label{eq:J_integral_estimate}
 \int_\ell^t J(r)\dd r
 \le\frac2{|\mathbb S^{n-1}|}\iint_{B_t\times B_t}
       \frac{v(x)v(y)^q}{|x-y|^{n-1}}\dd x\dd y
 \le C\bigl(\lambda F(t)+\lambda^{1-n}\bigr).
\end{equation}
\end{lemma}
\begin{proof}
We follow the argument of
\cite[Section~3.2]{wang2026liouvilletheoremsubcriticallaneemden}.
Fix $r>0$, $e\in\mathbb S^{n-1}$ and write
$G=G_{\tau,e}$ with $g=g_r$ and $a=\mathrm e^\tau$.
By Lemma~\ref{z_r_property} and \eqref{dir:gain},
\[
 \int(G-g_r)z_r
 \le\int_{B_r}(G-g_r)v+\int_{B_r^c}Gv.
\]
Inside $B_r$, since $v=g_r^{1/q}$ and $G\ge g_r$,
\[
 (G-g_r)v\le\int_{g_r}^G\ell^{1/q}\dd\ell
 =\frac q{q+1}\left(G^{1+1/q}-g_r^{1+1/q}\right).
\]
By stretching and equimeasurability,
$\int G^{1+1/q}=aF(r)$. Hence
\[
 \int_{B_r}(G-g_r)v\le\frac q{q+1}(a-1)F(r).
\]

For $y\in e^\perp$, $|y|<r$, write
\[
 s_r=\sqrt{r^2-|y|^2},\qquad x_\pm=y\pm s_re,\qquad
 m_{r,e}(y)=\int_\R g_r(y+he)\dd h.
\]
Since $G$ vanishes outside $A_aB_r$, by \eqref{dir:linegain}
and the uniform continuity of $v$ on $\overline B_{2r}$,
\begin{align*}
 &\int_{s_r<|h|<as_r}G(y+he)v(y+he)\dd h\\
 &\qquad\le(a-1)m_{r,e}(y)
 \bigl(v(x_+)+v(x_-)+o(1)\bigr),
\end{align*}
where $o(1)\to0$ uniformly in $y$ as $a\downarrow1$.
Consequently,
\[
 \limsup_{a\downarrow1}\frac1{a-1}\int_{B_r^c}Gv
 \le\int_{\substack{y\in e^\perp\\|y|<r}}
 \bigl(v(x_+)+v(x_-)\bigr)m_{r,e}(y)\dd y
 =:J_e(r).
\]

Denote by $\operatorname{Av}_e$ the spherical average over
$\mathbb S^{n-1}$ and put $J(r)=\operatorname{Av}_eJ_e(r)$.
Since $\operatorname{Av}_e(e\cdot\xi)^2=|\xi|^2/n$,
averaging \eqref{eq:variantion_inquality} in $e$ yields
\[
 \frac{n+2}{2n}\delta\int|\nabla z_r|^2
 +\frac{n+2s}{2n}[z_r]_{H^s}^2
 \le\frac q{q+1}F(r)+J(r),
\]
which gives \eqref{eq:average_estimate_J}.

It remains to estimate the integral of $J$. Put
$V=v\mathbf1_{B_t}$. Since $m_{r,e}\le m_{t,e}$ for $r<t$,
the change of variables $s=s_r$, $\dd r=(s/r)\dd s\le\dd s$
gives
\begin{align*}
 \int_\ell^t J_e(r)\dd r
 &\le\int_{e^\perp}m_{t,e}(y)
 \int_\R V(y+se)\dd s\dd y\\
 &=\int_{\R^n}V(x)\int_\R V(x+he)^q\dd h\dd x.
\end{align*}
By symmetry and polar coordinates,
\[
 \operatorname{Av}_e\int_\R V(x+he)^q\dd h
 =\frac2{|\mathbb S^{n-1}|}
 \int_{B_t}\frac{v(y)^q}{|x-y|^{n-1}}\dd y.
\]
This proves the first inequality in \eqref{eq:J_integral_estimate}.
Splitting the double integral into $|x-y|<\lambda$ and
$|x-y|\ge\lambda$, by Young's inequality and
\eqref{eq:mass_growth}, we obtain
\[
 \iint_{B_t\times B_t}
 \frac{v(x)v(y)^q}{|x-y|^{n-1}}\dd x\dd y
 \le C\lambda F(t)
 +\lambda^{1-n}\int_{B_t}v\int_{B_t}v^q
 \le C\bigl(\lambda F(t)+\lambda^{1-n}\bigr).
\]
The proof is complete.
\end{proof}

\subsection{Proof of nonexistence in the subcritical case}
\begin{proof}[Proof of Proposition~\ref{prop:F(1)<C}]
Let $1\le\rho<t<5/4$ and $d=t-\rho$. Choose
$\psi\in C_c^\infty(B_{t-d/4})$ such that $0\le\psi\le1$,
$\psi=1$ on $B_{\rho+d/4}$ and $|\nabla\psi|\le C_0/d$.
For instance, convolve $\mathbf1_{B_{t-d/2}}$ with a smooth
nonnegative mollifier supported in $B_{d/8}$.

We first derive the averaged inequality. Suppose for the moment
that $v$ is a continuous nonnegative weak supersolution. For
$\rho<r<\rho+d/4$, \eqref{eq:F(r)_variation_bound} and
\eqref{eq:average_estimate_J} yield
\[
 2F(r)\le E_\delta(\psi v)+E_\delta(z_r),\qquad
 E_\delta(z_r)\le\frac{2n}{n+2s}
               \left(\frac q{q+1}F(r)+J(r)\right).
\]
Since $q<q_s$, the number
$\sigma=1-\frac{2n}{n+2s}\frac q{q+1}$ is positive. Thus
$(1+\sigma)F(r)\le E_\delta(\psi v)+C J(r)$.
Averaging over this interval of length $d/4$ and using $J\ge0$
and \eqref{eq:J_integral_estimate}, we obtain, for $0<\lambda<1$,
\begin{align*}
 (1+\sigma)F(\rho)
 &\le E_\delta(\psi v)+\frac{4C}{d}\int_\rho^{\rho+d/4}J(r)\dd r\\
 &\le E_\delta(\psi v)+\frac{C}{d}
                \bigl(\lambda F(t)+\lambda^{1-n}\bigr).
\end{align*}

This last inequality holds for the weak solution in the proposition.
Indeed, $q+1<2n/(n-2)$, so $v\in L^{q+1}_{\rm loc}$ by Sobolev
embedding. Let $v_j=\varphi_j*v$ for nonnegative standard
mollifiers $\varphi_j$. Translation invariance and Jensen's
inequality give
\[
 L_\delta v_j=\varphi_j*v^q\ge v_j^q .
\]
The constants above are independent of $j$ by Lemma~\ref{lem:weak-mass}.
Since $v_j\to v$ in $L^{q+1}(B_t)$ and $\psi v_j\to\psi v$ in
$H^1(\R^n)$, we may pass to the limit in the averaged inequality.
We now apply \eqref{eq:energy_estimate} to the solution $v$.
As $\delta\le1$ and $d<1$, it follows that
\[
 (1+\sigma)F(\rho)\le F(t)+Cd^{-2}\int_{B_t}v^2
   +Cd^{-n-2s}+\frac{C}{d}\bigl(\lambda F(t)+\lambda^{1-n}\bigr).
\]

If $q\ge2$, then H\"older's inequality and \eqref{eq:mass_growth}
give $\int_{B_t}v^2\le C$. If $1<q<2$, we interpolate instead,
\[
 \int_{B_t}v^2
 =\int_{B_t}(v^q)^{q-1}(v^{q+1})^{2-q}
 \le\left(\int_{B_t}v^q\right)^{q-1} F(t)^{2-q}
 \le C F(t)^{2-q}.
\]
In the latter case Young's inequality with conjugate exponents
$1/(2-q)$ and $1/(q-1)$ gives
\[
 Cd^{-2}\int_{B_t}v^2
 \le\frac{\sigma}{4}F(t)+C_\sigma d^{-2/(q-1)}.
\]
Choose $\lambda=cd$ with $0<c<1$ so small that $Cc\le\sigma/4$.
Then $d^{-1}\lambda^{1-n}=c^{1-n}d^{-n}$. Setting
\[
 M=\max\left\{n+2s,\frac{2}{q-1}\right\},
 \qquad \mu=\frac{1+\sigma/2}{1+\sigma}<1,
\]
we obtain in both cases
\begin{equation}\label{radius:input}
 F(\rho)\le\mu F(t)+C(t-\rho)^{-M}.
\end{equation}

Choose $\mu^{1/M}<\zeta<1$ and set
\[
 S=\sup_{1\le\rho<5/4}(5/4-\rho)^M F(\rho).
\]
This supremum is finite for each $v$ since $F(5/4)<\infty$.
Given $\rho$, put $t=5/4-\zeta(5/4-\rho)$. Then
$t-\rho=(1-\zeta)(5/4-\rho)$, and \eqref{radius:input} gives
\[
 (5/4-\rho)^M F(\rho)
 \le\mu\zeta^{-M}(5/4-t)^M F(t)+C(1-\zeta)^{-M}.
\]
Taking the supremum yields
$S\le\mu\zeta^{-M}S+C(1-\zeta)^{-M}$. Since $\mu\zeta^{-M}<1$,
\[
 F(1)\le4^M S\le\frac{4^M C(1-\zeta)^{-M}}{1-\mu\zeta^{-M}}.
\]
The bound depends only on $n,s,q$ and is uniform for $0<\delta\le1$.
\end{proof}

Applying Proposition~\ref{prop:F(1)<C} to $v_R(x)=R^\gamma u(Rx)$
with $\delta_R=R^{2s-2}$ gives, for $R\ge1$,
\[
 \int_{B_R}u^{q+1}
 =R^{n-\gamma(q+1)}\int_{B_1}v_R^{q+1}
 \le CR^{n-\gamma(q+1)}.
\]
Since $n-\gamma(q+1)<0$ for $1<q<q_s$, letting $R\to\infty$
yields $u\equiv0$. This proves Theorem~\ref{thm:main}\textup{(i)}
in the subcritical case.

\section{Uniform estimates and compactness}\label{sec:compactness}

Put $m=n-2s$, $\beta=1-s$ and $\gamma=2s/(q-1)$.
We use $\widehat u(\xi)=\int e^{-ix\cdot\xi}u(x)\dd x$ and
\begin{equation}\label{eq:gagliardo}
 [u]_{H^s}^2=\|(-\Delta)^{s/2}u\|_2^2
 =\frac{c_{n,s}}2\iint\frac{|u(x)-u(y)|^2}{|x-y|^{n+2s}}\dd x\dd y,
 \quad c_{n,s}=\frac{4^s\Gamma(n/2+s)}{\pi^{n/2}|\Gamma(-s)|}.
\end{equation}

\subsection{The two kernels}

For $\delta>0$ write
\[
 \widehat\Gamma_\delta=\frac1{|\xi|^{2s}+\delta|\xi|^2},
 \qquad \widehat K_\delta=\frac1{1+\delta|\xi|^{2\beta}}.
\]
Put $\Gamma_0=I_{2s}=\kappa_{n,s}|x|^{-m}$, where
$\kappa_{n,s}=\Gamma(n/2-s)/(4^s\pi^{n/2}\Gamma(s))$.
We recall the estimates needed below, cf.~\cite{GLX,LWX}.

Let $H_t$ be the Gaussian heat kernel and put
$w_\delta(t)=\delta^{-1}E_\beta(-t^\beta/\delta)$, where
$E_\beta(z)=\sum_{k\ge0}z^k/\Gamma(1+\beta k)$.
The Laplace transform of $w_\delta$ is
$\lambda^{-s}/(1+\delta\lambda^\beta)$. Hence
\begin{equation}\label{pre:heat}
 \Gamma_\delta=\int_0^\infty H_tw_\delta(t)\dd t,\qquad
 K_\delta=\int_0^\infty H_t(-\delta w_\delta'(t))\dd t .
\end{equation}
Indeed, take $\lambda=|\xi|^2$ and integrate by parts for the
second formula. By \cite{Pollard,Mainardi}, $w_\delta$ decreases
from $1/\delta$ to zero, $w_\delta(t)\asymp(\delta+t^\beta)^{-1}$
and $w_\delta(t)\to w_0(t)=t^{s-1}/\Gamma(s)$ as $\delta\downarrow0$.
Thus both kernels are positive and radially decreasing and $\int K_\delta=1$.

For $r=|x|>0$ and $j\ge0$,
\begin{equation}\label{pre:kernel}
 \Gamma_\delta(r)\asymp\frac{r^{2-n}}{\delta+r^{2\beta}},
 \qquad |D^j\Gamma_\delta(x)|\le C_j r^{-j}\Gamma_\delta(r).
\end{equation}
For the lower bound integrate over $r^2<t<2r^2$. For the upper
bound use $w_\delta\le Ct^{s-1}$ and $\delta w_\delta\le1$
separately and set $t=r^2u$. The derivative estimate follows from
$|D^jH_t(x)|\le C_jr^{-j}H_t(x/\sqrt2)$.
Dominated convergence in \eqref{pre:heat}, then in $x$ using
$Cr^{-m}$, gives $\Gamma_{\delta_j}\to\Gamma_\delta$ off zero
and in $L^1_{\rm loc}$ whenever $\delta_j\to\delta\ge0$.

By scaling and the multiplier identities,
\begin{equation}\label{pre:riesz-resolvent}
 I_{2s}*K_\delta=\Gamma_\delta,\quad
 K_\delta(x)=h^{-n}K_1(x/h),\quad h=\delta^{1/(2\beta)}.
\end{equation}
Moreover, away from zero,
\begin{equation}\label{pre:resolvent-comparison}
 K_\delta=\delta\Delta\Gamma_\delta
 \le C\min\{r^{-n},\delta r^{-2}\Gamma_\delta(r)\}.
\end{equation}
Here $|B_r|K_\delta(r)\le1$. Convolution with $K_\delta$ multiplies
the Fourier transform of $I_{2s}$ or $\Gamma_\delta$ by
$\widehat K_\delta$, by Fubini against Schwartz tests $\phi$.
Indeed the physical convolutions with $|\phi|$ are bounded and
$\int|\xi|^{-2s}|\widehat\phi(\xi)|\dd\xi<\infty$.

\subsection{Representation and decay}

\begin{lemma}\label{pre:green}
Let $\delta>0$. For bounded compactly supported $g$,
$z_g=\Gamma_\delta*g$ and $(-\Delta)^sz_g=K_\delta*g$ in distributions.
Every nonnegative classical entire solution $v\in L_{2s}$ of
$L_\delta v=v^q$ satisfies
\[
 v=\Gamma_\delta*v^q,\qquad (-\Delta)^sv=K_\delta*v^q.
\]
\end{lemma}

\begin{proof}
For the first assertion restrict $\widehat\Gamma_\delta\widehat g$
to $j^{-1}<|\xi|<j$. The inverse transforms converge in energy since
$\int\widehat\Gamma_\delta|\widehat g|^2<\infty$ by $g\in L^1\cap L^2$
and $n>2s$. Testing identifies the limit with $z_g$.
The second identity follows by multiplication by $|\xi|^{2s}$.

Put $f=v^q$. By Lemma~\ref{z_r_property},
$z_r=\Gamma_\delta*(f\mathbf1_{B_r})\uparrow w\le v$.
For bounded $x$ and large $|y|$,
$\Gamma_\delta(x-y)+K_\delta(x-y)\le C_\delta\Gamma_\delta(y)$,
integrable against $f$ since $w(0)<\infty$. Thus both potentials
are continuous by local integrability of the kernels and uniform
tail convergence. Passing to distributions using $z_r\le v\in L_{2s}$
gives $L_\delta w=f$ and $(-\Delta)^sw=K_\delta*f$.
By \cite[Corollary~1.3]{FW}, $v-w$ is affine, hence constant by
nonnegativity. A positive constant would imply
$w(0)=\infty$ since $\int\Gamma_\delta=\infty$. Thus $v=w$.
\end{proof}

\begin{lemma}\label{pre:mass}
Let $0\le\delta\le1$ and $0\le v=\Gamma_\delta*v^q$ on $\R^n$.
Then uniformly in $x\in\R^n$ and $R\ge1$,
\begin{equation}\label{pre:massbounds}
 \int_{B_R(x)}v^q\le CR^{m-\gamma},\qquad
 \int_{B_R(x)}v\le CR^{n-\gamma}.
\end{equation}
Consequently, for radial nonincreasing $v$,
\begin{equation}\label{pre:radial-decay}
 v(R)\le CR^{-\gamma},
\end{equation}
and if $v\in H^1_{\rm loc}(\R^n)$ and $\nabla v\in L^2(\R^n)$,
then
\begin{equation}\label{pre:finite-gradient}
 \|v\|_{2^*}\le C\|\nabla v\|_2,\qquad
 2^*=\frac{2n}{n-2}.
\end{equation}
Moreover,
\begin{equation}\label{pre:Gtail}
 \int_{|x-y|>R}\Gamma_\delta(x-y)v(y)^q\dd y
 \le CR^{-\gamma},\qquad
 \int_{|x-y|>R}K_\delta(x-y)v(y)\dd y
 \le C\delta R^{-2\beta-\gamma},
\end{equation}
where the second estimate holds for $\delta>0$.
\end{lemma}

\begin{proof}
The estimates in \eqref{pre:massbounds} coincide with those
in Lemma~\ref{lem:weak-mass}. Here they also follow directly
from the integral equation. Indeed, putting
$N=\int_{B_R(x)}v^q$, by \eqref{pre:kernel} we have
$v\ge cR^{-m}N$ throughout $B_R(x)$. Thus
\[
 N\ge cR^{n-mq}N^q.
\]
This gives the first estimate in \eqref{pre:massbounds}
and H\"older's inequality gives the second.
For radial nonincreasing $v$, we immediately obtain
\[
 v(R)\le\frac1{|B_R|}\int_{B_R}v\le CR^{-\gamma}.
\]

To prove \eqref{pre:finite-gradient}, write
$v_R=|B_R|^{-1}\int_{B_R}v$. By \eqref{pre:massbounds},
$v_R\to0$ as $R\to\infty$. The Sobolev--Poincar\'e
inequality gives
\[
 \left(\int_{B_R}|v-v_R|^{2^*}\dd x\right)^{1/2^*}
 \le C\left(\int_{B_R}|\nabla v|^2\dd x\right)^{1/2}
 \le C\|\nabla v\|_2.
\]
Letting $R\to\infty$ and applying Fatou's lemma yields
\eqref{pre:finite-gradient}.

Finally, by \eqref{pre:kernel} and
\eqref{pre:resolvent-comparison},
\[
 \Gamma_\delta(z)\le C|z|^{-m},\qquad
 K_\delta(z)\le C\delta|z|^{-n-2\beta}.
\]
Hence, by \eqref{pre:massbounds},
\begin{align*}
 \int_{|x-y|>R}\Gamma_\delta(x-y)v(y)^q\dd y
 &\le C\sum_{j=0}^\infty(2^jR)^{-m}
       \int_{B_{2^{j+1}R}(x)}v^q\\
 &\le C\sum_{j=0}^\infty(2^jR)^{-\gamma}
 \le CR^{-\gamma}.
\end{align*}
Similarly,
\begin{align*}
 \int_{|x-y|>R}K_\delta(x-y)v(y)\dd y
 &\le C\delta\sum_{j=0}^\infty(2^jR)^{-n-2\beta}
       \int_{B_{2^{j+1}R}(x)}v\\
 &\le C\delta\sum_{j=0}^\infty(2^jR)^{-2\beta-\gamma}
 \le C\delta R^{-2\beta-\gamma}.
\end{align*}
This proves \eqref{pre:Gtail}.
\end{proof}

At $q=q_s$ we write $a=\gamma=m/2$ and $b=aq_s=n-a$.

\subsection{Interior estimates}

\begin{lemma}\label{pre:regularity}
Suppose $0\le\delta_j\le1$, $v_j\ge0$ on $\R^n$ and
$v_j=\Gamma_{\delta_j}*v_j^q$ in an open set $\Omega$.
Local uniform boundedness in $\Omega$ implies uniform
$C^{1,s}$ bounds on compact subsets. If $v_j$ are also locally
uniformly bounded away from zero, the same holds in every $C^k$.
\end{lemma}

\begin{proof}
On $B_{4r}(x_0)\Subset\Omega$ take a smooth cutoff $\chi$
supported in $B_{3r}(x_0)$ and equal to one on $B_{2r}(x_0)$.
By \eqref{pre:kernel} the potential of $(1-\chi)v_j^q$ satisfies
\[
 |D^k[\Gamma_{\delta_j}*((1-\chi)v_j^q)](x)|
 \le C_{k,r}\int\Gamma_{\delta_j}(x_0-y)v_j(y)^q\dd y
 =C_{k,r}v_j(x_0)
\]
on $B_r(x_0)$, since $|x-y|\asymp|x_0-y|$ and $|x_0-y|\ge2r$ there on the
support of the source.

For $g=\chi v_j^q$ put $S_tg=H_t*g$. The part $t\ge1$ in
\eqref{pre:heat} is smooth with uniform bounds since
$\|D^kS_tg\|_\infty\le C_k t^{-(n+k)/2}\|g\|_1$.
For $0<t<1$, $0\le\theta<1$ and $k=1,2$, subtracting $g(x)$
under the integral gives
\[
 \|D^kS_tg\|_\infty\le C\|g\|_{C^\theta}t^{(\theta-k)/2}.
\]
At $\theta=0$ use only the supremum norm. For $d=|h|$,
\[
 |S_tg(x+h)-S_tg(x)|
 \le C\|g\|_{C^\theta}\min\{d^\theta,d\,t^{(\theta-1)/2}\}
 \le C\|g\|_{C^\theta}d^\alpha t^{(\theta-\alpha)/2}
\]
if $\theta<\alpha<\min\{1,\theta+2s\}$. This is integrable against
$w_{\delta_j}(t)\dd t\le Ct^{s-1}\dd t$. Since the power is Lipschitz
on bounded intervals, repeat on smaller balls with
$\alpha=\min\{\theta+s,1-s/2\}$ until $\theta=1-s/2$.
The gradient and Hessian bounds now give
\[
 |\nabla S_tg(x+h)-\nabla S_tg(x)|
 \le C\|g\|_{C^\theta}d^s t^{(\theta-1-s)/2}.
\]
The resulting time integral is bounded by $C\int_0^1t^{s/4-1}\dd t$.
This proves the first claim. On compact subsets where $v_j$ stay
positive uniformly, all derivatives of the power are bounded on
their range. Moving derivatives onto $\chi v_j^q$ and repeating
the same estimates proves the second claim by induction.
\end{proof}

\subsection{The two limiting equations}

\begin{lemma}\label{pre:compact}
Let $0\le\delta_j\le1$, $\delta_j\to\delta_\infty$ and
$0\le v_j=\Gamma_{\delta_j}*v_j^q$ in $\R^n$.
If $v_j(0)\ge c>0$ and $v_j\le A$ in $B_{R_j}$ for $R_j\to\infty$,
a subsequence converges in every $C^k_{\rm loc}$ to $0<V\le A$
satisfying $V=\Gamma_{\delta_\infty}*V^q$ and
$L_{\delta_\infty}V=V^q$.
\end{lemma}

\begin{proof}
Lemma~\ref{pre:regularity} gives local uniform convergence
along a subsequence, with $0\le V\le A$ and $V(0)\ge c$.
Fix $x\in\R^n$ and $L\ge1$. The $L^1(B_L)$ convergence
of the kernels following \eqref{pre:kernel} and the
uniform convergence of $v_j^q$ on $\overline{B_L(x)}$ give
\[
 \int_{B_L(x)}\Gamma_{\delta_j}(x-y)v_j(y)^q\dd y
 \longrightarrow
 \int_{B_L(x)}\Gamma_{\delta_\infty}(x-y)V(y)^q\dd y.
\]
The complementary integral is at most $CL^{-\gamma}$
by \eqref{pre:Gtail}. Passing to the limit at this fixed
$L$ gives
\[
 0\le V(x)-
 \int_{B_L(x)}\Gamma_{\delta_\infty}(x-y)V(y)^q\dd y
 \le CL^{-\gamma}.
\]
Letting $L\to\infty$ gives the integral equation.

Since $V(0)>0$ and $V$ is continuous, $V^q$ is positive
on a ball. Kernel positivity now gives $V>0$ everywhere.
Thus $v_j$ eventually have a common positive lower bound
on each compact set. Lemma~\ref{pre:regularity} gives
uniform local bounds on all their derivatives.
A diagonal subsequence therefore converges to $V$ in
$C^k_{\rm loc}(\R^n)$ for every finite $k$.

Finally, put
\[
 V_R=\Gamma_{\delta_\infty}*(V^q\mathbf1_{B_R}).
\]
For any $\phi\in C_c^\infty(\R^n)$, we have
\[
 \int_{\R^n}V_R L_{\delta_\infty}\phi\dd x
 =\int_{B_R}V^q\phi\dd x.
\]
Since $0\le V_R\uparrow V\le A$ and
$L_{\delta_\infty}\phi\in L^1(\R^n)$, letting $R\to\infty$
gives $L_{\delta_\infty}V=V^q$.
\end{proof}

\begin{lemma}\label{pre:bounds}
For $1<q<q_1$ every positive classical entire solution
$u\in L_{2s}$ of $L_1u=u^q$ satisfies
$\|u\|_\infty+\|\nabla u\|_\infty\le C(n,s,q)$.
\end{lemma}

\begin{proof}
If the supremum bound fails, choose $u_j$ and $y_j$ with
$u_j(y_j)^{(q-1)/2}\ge2j$. We give a ball version of the
selection argument in \cite{PQS}. On $\overline{B_1(y_j)}$
maximize
\[
 (1-|x-y_j|)u_j(x)^{(q-1)/2}
\]
at $x_j$, and put
\[
 d_j=1-|x_j-y_j|,\qquad H_j=u_j(x_j),\qquad
 \ell_j=H_j^{-(q-1)/2}.
\]
Comparison with $y_j$ gives $d_j/\ell_j\ge2j$, hence
$\ell_j\le(2j)^{-1}$. For $|x-x_j|\le j\ell_j$, the distance
to the boundary is at least $d_j/2$, so maximality gives
\[
 u_j(x)^{(q-1)/2}\le2H_j^{(q-1)/2}.
\]
Thus
\[
 v_j(z)=H_j^{-1}u_j(x_j+\ell_jz),\qquad
 v_j(0)=1,\qquad v_j\le2^{2/(q-1)}\quad\text{in }B_j.
\]

Let
\[
 G_j(z)=\ell_j^{n-2}\Gamma_1(\ell_jz),\qquad
 T_j(z)=\ell_j^nK_1(\ell_jz).
\]
Using $\ell_j^2H_j^{q-1}=1$, the two identities of
Lemma~\ref{pre:green} and the original equation give
\[
 v_j=G_j*v_j^q,\qquad
 -\Delta v_j=v_j^q-T_j*v_j^q.
\]
By \eqref{pre:resolvent-comparison} at $\delta=1$,
\[
 T_j(z)\le C|z|^{-2}G_j(z).
\]
The correction can therefore be estimated on the whole
ball $B_{j/2}$. For $j\ge4$, $|x|\le j/2$ and
$|z|\le\sqrt j$, we have $x-z\in\overline{B_j}$ and hence
$v_j(x-z)\le2^{2/(q-1)}$.
Splitting the convolution at $\sqrt j$ and using
$\ell_j\le(2j)^{-1}$ gives
\begin{align*}
 0\le(T_j*v_j^q)(x)
 &\le C\int_{B_{\ell_j\sqrt j}}K_1(y)\dd y
      +Cj^{-1}(G_j*v_j^q)(x)\\
 &\le C\int_{B_{1/(2\sqrt j)}}K_1(y)\dd y
      +Cj^{-1}\longrightarrow0,
\end{align*}
since $K_1\in L^1(\R^n)$ and $G_j*v_j^q=v_j$.

Both $v_j$ and $\Delta v_j$ are now locally uniformly bounded.
Interior $W^{2,p}$ estimates for the Poisson equation with
$p>n$ give local compactness in $C^1$.
The limit $V$ satisfies
\[
 V(0)=1,\qquad 0\le V\le2^{2/(q-1)},\qquad
 -\Delta V=V^q\quad\text{in }\R^n.
\]
Elliptic regularity and the strong maximum principle give
a positive classical solution, contradicting
\cite[Theorem~1.1]{GS} for $q<q_1$.

Finally, the bound for $u$ and the unit mass of $K_1$ give
\[
 |\Delta u|=|K_1*u^q-u^q|\le2\|u\|_\infty^q.
\]
The same interior estimate on all unit balls gives the
uniform bound for $\nabla u$.
\end{proof}

\subsection{Dilation identities}

For Section~\ref{sec:existence} let $L_\delta v=v^q=f$ with
$\delta>0$ and $v$ as in Lemma~\ref{pre:green}. Set
$J_\delta(r)=-r\Gamma_\delta'(r)$. For $X\in C_c^1(\R^n;\R^n)$,
\begin{equation}\label{pr:field}
 \frac2{q+1}\int(\operatorname{div}X)v^{q+1}
 =\iint\frac{(X(x)-X(y))\cdot(x-y)}{|x-y|^2}
 J_\delta(x-y)f(x)f(y)\dd x\dd y .
\end{equation}
Indeed integrate by parts, insert $\nabla v=\nabla\Gamma_\delta*f$
and interchange $x,y$ in half the integral. This is legitimate by
\eqref{pre:kernel}, since $|\nabla\Gamma_\delta|$ is bounded by
$C\delta^{-1}r^{1-n}$ near zero and by $C\Gamma_\delta$ at infinity.
Moreover,
\begin{equation}\label{pre:kernel-identity}
 m v-J_\delta*f=2\beta(v-K_\delta*v).
\end{equation}
Differentiate $\lambda^m\Gamma_\delta(\lambda x)
=\Gamma_{\delta\lambda^{-2\beta}}(x)$ at one. The left derivative
is $m\Gamma_\delta-J_\delta$ and the Fourier transform of the right
derivative is $2\beta\widehat\Gamma_\delta(1-\widehat K_\delta)$.
Near one the derivatives are dominated by $C\Gamma_\delta$ and
$C|\xi|^{-2s}$ in the respective variables, allowing differentiation
against Schwartz tests. Since $J_\delta\le C\Gamma_\delta$,
the identity gives $0\le K_\delta*\Gamma_\delta\le C\Gamma_\delta$.
Convolving with $f$ proves \eqref{pre:kernel-identity}.

\subsection{The critical energy estimate}

Write $f=v^q$, $F(r)=\int_{B_r}v^{q+1}$ and
\begin{equation}\label{pr:Qt}
 Q[v]=\frac12\iint_{B_1\times B_1}K_\delta(x-y)
 (f(x)-f(y))(v(x)-v(y))\dd x\dd y .
\end{equation}

\begin{proposition}\label{pr:coercivity}
Let $v\in L_{2s}$ be a positive classical entire solution of
$L_\delta v=v^q$, $0<\delta\le1$, $1<q\le q_s$. Then
\begin{equation}\label{pr:coercivity-bound}
 \left(\frac{2n}{q+1}-m\right)F(1)
 +2\beta\left(\delta\int_{B_1}|\nabla v|^2+Q[v]\right)
 \le C(1+F(2))^{1-1/n},
\end{equation}
where $C$ depends only on $n,s,q$.
\end{proposition}

\begin{proof}
Put $d_q=2n/(q+1)-m$, $I=(1,3/2)$ and
\[
 D(r)=F(r)-E_\delta(z_r)=\int_{B_r}f(v-z_r)\ge0,\qquad
 A_r=\delta\int|\nabla z_r|^2.
\]
By \eqref{eq:average_estimate_J} in Lemma~\ref{lem:chord},
\[
 d_q F(r)+2\beta A_r\le(n+2s)D(r)+2nJ(r).
\]
At $q=q_s$ only the first term on the left vanishes.

\emph{Comparison with one cutoff.}
For $r\in I$ and $0<h\le1/4$ let
$\psi_r(x)=\eta_0((|x|-r)/h)$, where $\eta_0$ is smooth,
equals one on $(-\infty,0]$, vanishes on $[1,\infty)$ and
takes values in $[0,1]$. Since $B_\delta(z_r,\psi_r v)=F(r)$,
\begin{equation}\label{pre:loss}
 D(r)+E_\delta(\psi_r v-z_r)=E_\delta(\psi_r v)-F(r).
\end{equation}
In particular
$\delta\int_{B_1}|\nabla v|^2\le2A_r+2E_\delta(\psi_r v-z_r)$.

Set $\mathcal F=1+F(2)$ and $h=\mathcal F^{-1/n}/8$.
We claim that
\begin{equation}\label{pre:cutmean}
 \int_I\bigl(E_\delta(\psi_r v)-F(r)\bigr)\dd r\le Ch^{1-n}.
\end{equation}
We average the cutoff errors before estimating them. First,
\[
 \int_{B_{7/4}}v^2\le Ch^{2s-n},\qquad
 \delta\int_{B_{7/4}}v^2\le Ch^{2-n}.
\]
Indeed, for $(c,\alpha)=(1,2s),(\delta,2)$ we have
$c\Gamma_\delta(z)\le C|z|^{\alpha-n}$. Insert
$v=\Gamma_\delta*f$ in one factor. On $|x-y|<h$ use
$(q+1)v(x)f(y)\le v(x)^{q+1}+qv(y)^{q+1}$.
Since $x\in B_{7/4}$ implies $y\in B_2$ in this region,
the near part costs $Ch^\alpha F(2)$.
The far part costs $Ch^{\alpha-n}$ by \eqref{pre:massbounds}
on $B_3$ and \eqref{pre:Gtail} outside $B_3$.
Both bounds follow since $h^n F(2)\le1$.

Testing with $\psi_r^2v$ as in the proof of \eqref{eq:energy_estimate} gives
\begin{align*}
 E_\delta(\psi_r v)-F(r)
 &\le F(r+h)-F(r)+\delta\int v^2|\nabla\psi_r|^2\\
 &\quad+\frac{c_{n,s}}2\iint v(x)v(y)
 \frac{|\psi_r(x)-\psi_r(y)|^2}{|x-y|^{n+2s}}\dd x\dd y .
\end{align*}
The shell term integrates to at most $hF(2)$ by Tonelli.
Since $\int_I|\nabla\psi_r(x)|^2\dd r\le C/h$, the local error
is at most $Ch^{-1}\delta\int_{B_{7/4}}v^2\le Ch^{1-n}$.
For the fractional error, with $d=|x-y|$,
\[
 \int_I|\psi_r(x)-\psi_r(y)|^2\dd r
 \le C(h+d)\min\{1,d^2/h^2\}\le C\min\{d,d^2/h\}.
\]
Indeed the difference vanishes outside an interval of length
at most $h+d$. For $d<h$ use $2v(x)v(y)\le v(x)^2+v(y)^2$.
Both points then lie in $B_{7/4}$ whenever the difference is nonzero,
since $r+2h\le7/4$. Thus this part is at most
\[
 Ch^{-1}\int_{B_{7/4}}v^2\int_{|z|<h}|z|^{2-n-2s}\dd z
 \le Ch^{1-n}.
\]
For $h\le d<1$ we may assume $x\in B_{7/4}$ by symmetry.
For such $x$ and $0<\rho\le2$,
\[
 \int_{B_\rho(x)}v\le C\rho^{2s}.
\]
Indeed for $\rho<1$ insert $v=\Gamma_\delta*f$. Sources in $B_4$
contribute at most $C\rho^{2s}\int_{B_4}f$ since
$\sup_z\int_{B_\rho(x)}|y-z|^{-m}\dd y\le C\rho^{2s}$.
The rest contributes $C\rho^n$ by \eqref{pre:Gtail}.
For $\rho\ge1$ use \eqref{pre:massbounds}.
Thus on $u\le d<2u$, $u=2^jh<1$, the averaged error is at most
\[
 Cu^{1-n-2s}\int_{B_{7/4}}v(x)
       \int_{B_{2u}(x)}v(y)\dd y\dd x\le Cu^{1-n}.
\]
Summing gives $Ch^{1-n}$. For $d\ge1$ use $|\psi_r(x)-\psi_r(y)|\le1$
and \eqref{eq:tail_decay} centered at $x$ to get $C$.
This proves \eqref{pre:cutmean}.

\emph{The resolvent term.}
Put $g_r=f\mathbf1_{B_r}$. Testing $(-\Delta)^sz_r=K_\delta*g_r$
with $z_r$ by density gives
$\int g_r(K_\delta*z_r)=[z_r]_{H^s}^2$ by symmetry.
This test is admissible since $K_\delta*g_r\in L^{2n/(n+2s)}$.
Enlarge both balls in \eqref{pr:Qt} to $B_r$ by positivity.
Using symmetry, $\int K_\delta=1$ and $v\ge z_r$, we obtain
\begin{align*}
 Q[v]&\le F(r)-\int g_r(K_\delta*v)+T(r)
 \le D(r)+A_r+T(r),\\
 T(r)&=\int_{B_r}f(x)\int_{B_r^c}K_\delta(x-y)v(y)\dd y\dd x .
\end{align*}
For each pair the admissible radii have length at most
$\min\{1,|x-y|\}$. For $|x-y|<h$ use Young's inequality as above
and $\int K_\delta=1$, giving $ChF(2)$. For $h\le|x-y|<1$ use
$|x-y|K_\delta(x-y)\le Ch^{1-n}$ and \eqref{pre:massbounds}.
The rest is bounded by \eqref{pre:Gtail}. Thus
$\int_I T(r)\dd r\le Ch^{1-n}$.

Since $d_q\ge0$, the left side of \eqref{pr:coercivity-bound}
is bounded by
\[
 d_qF(r)+6\beta A_r+4\beta E_\delta(\psi_r v-z_r)
 +2\beta(D(r)+T(r))
 \le C\bigl(J(r)+T(r)+E_\delta(\psi_r v)-F(r)\bigr)
\]
by \eqref{pre:loss} and the first inequality of the proof.
Average in $r\in I$, use \eqref{pre:cutmean} and
\eqref{eq:J_integral_estimate} with $\lambda=h$, and recall that
$h^{1-n}=8^{n-1}\mathcal F^{1-1/n}$.
\end{proof}

\begin{lemma}\label{pr:good-radii}
If $Y\ge1$ grows at most polynomially and
$Y(r)\le C Y(br)^\theta$ for $r\ge r_0>0$, $b>1$, $0<\theta<1$,
then $Y(r)\le C^{1/(1-\theta)}$ for $r\ge r_0$.
\end{lemma}

\begin{proof}
Iterate $k$ times and use
$\theta^k\log Y(b^kr)=O_r((1+k)\theta^k)\to0$.
\end{proof}

\section{Kelvin comparison and growth at small values}\label{sec:kelvin}

Let $q=q_s$, $m=n-2s$, $a=m/2$, and $\beta=1-s$. Our aim is to show
that wherever $u(x)$ is small, $u$ takes a value larger than $2u(x)$
within distance $Cu(x)^{-1/a}$. Otherwise, rescaling about a sequence
of such points gives a positive bounded solution of the pure fractional
critical equation. By \cite[Theorem~2]{CLZ}, this limit has the form
\[
 V(x)=C\left(\frac{\ell}{\ell^2+|x-z|^2}\right)^a.
\]
Here $z\in\R^n$ is the center, $\ell>0$ the scale, and $C>0$ the
normalizing constant. To see how the local term rules out this limit, write
$\mathcal D_z v(x)=a v(x)+(x-z)\cdot\nabla v(x)$. Along each ray
from $z$ in a unit direction $\omega$, the derivative of $r^a v(z+r\omega)$ is
$r^{a-1}\mathcal D_z v(z+r\omega)$. For the bubble, with $r=|x-z|$,
differentiating $V'= -2arV/(\ell^2+r^2)$ gives
\begin{equation}\label{kv:bubble}
 \mathcal D_z V=aV\frac{\ell^2-r^2}{\ell^2+r^2},\qquad
 \Delta V=mV\frac{2\beta r^2-n\ell^2}{(\ell^2+r^2)^2}.
\end{equation}
Thus $\mathcal D_z V$ first vanishes at $r=\ell$, while $\Delta V$
is still strictly negative there. The next lemma shows why this sign
pattern is impossible when the coefficient of $-\Delta$ is positive.

\begin{lemma}[Kelvin comparison at the critical exponent]\label{kv:local}
Let $0<\delta\leq 1$ and let $u\in L_{2s}(\R^n)$ be a positive classical
entire solution of $L_\delta u=u^q$. There is no ball $B_R(z)$ with
\begin{equation}\label{kv:forbidden}
 \Delta u<0,\quad \mathcal D_z u>0\quad\text{in }B_R(z),\qquad
 \mathcal D_z u(\xi)=0\quad\text{at some }\xi\in\partial B_R(z).
\end{equation}
\end{lemma}

\begin{proof}
Translate \(z\) to the origin and suppose that \eqref{kv:forbidden} holds.
Set \(Z(x)=2\mathcal D_0u(x)=mu(x)+2x\cdot\nabla u(x)\).
Write \(X=(x,t)\in\R^{n+1}_+\),
\(\rho=|X|\), \(r=|x|\), and \(w(t)=t^{1-2s}\). Let \(U\) be the positive
Poisson extension of \(u\), which exists by the tail assumption. With the
normalization \(d_s>0\) of the extension theorem \cite{CS},
\[
  \operatorname{div}(w\nabla U)=0,\qquad
  \mathcal N_s U(x):=-d_s\lim_{t\downarrow0}w(t)\partial_tU(x,t)=(-\Delta)^su(x).
\]

First, we derive the reflected boundary equation. For \(0<\lambda\le R\), define the exterior half-domain
\(\Omega_\lambda=\{X:t>0,\ \rho>\lambda\}\) and its flat boundary
\(E_\lambda=\{x:r>\lambda\}\). Set
\[
  U_\lambda(X)=\left(\frac{\lambda}{\rho}\right)^m
      U\left(\frac{\lambda^2X}{\rho^2}\right),\qquad
  W_\lambda=U-U_\lambda,\qquad
  u_\lambda=U_\lambda(\cdot,0),\quad D_\lambda=u-u_\lambda.
\]
Kelvin covariance of the extension equation gives
\(\operatorname{div}(w\nabla W_\lambda)=0\) in \(\Omega_\lambda\),
and \(W_\lambda=0\) on the inner hemisphere.
On \(E_\lambda\), write \(\kappa=\lambda/r\) and \(y=\lambda^2x/r^2\).
The conormal derivative of \(U_\lambda\) is
\(\kappa^{n+2s}(\mathcal N_s U)(y)\). For the ordinary Laplacian, the product
and chain rules give
\[
  \Delta u_\lambda(x)=\kappa^{m+4}\Delta u(y)
        +\frac{2(1-s)\kappa^m}{r^2}Z(y).
\]
Since \(mq=n+2s\), subtraction of the two boundary equations yields
\begin{align}
  \mathcal N_s W_\lambda-\delta\Delta D_\lambda
    &=u^q-u_\lambda^q+\delta F_\lambda,\label{kv:ext-boundary}\\
  F_\lambda
    &=\kappa^{n+2s}\bigl(\kappa^{4(1-s)}-1\bigr)\Delta u(y)
      +\frac{2(1-s)\kappa^m}{r^2}Z(y).\label{kv:ext-forcing}
\end{align}
Here \(r>\lambda\) gives \(\kappa<1\) and \(y\in B_R\).
Both terms in \eqref{kv:ext-forcing} are therefore strictly positive.

Then we apply the moving sphere argument, involving a comparison by a trace estimate.
Put \(P=q+1=2n/(n-2s)\), \(f^-=\max\{-f,0\}\), and
\(A_\lambda=\{x\in E_\lambda:D_\lambda(x)<0\}\).
Testing the extension equation with \(W_\lambda^-\), using
\eqref{kv:ext-boundary} on \(E_\lambda\), and integrating by parts gives
\begin{equation}
  d_s\int_{\Omega_\lambda}w|\nabla W_\lambda^-|^2\dd X
  +\delta\int_{E_\lambda}|\nabla D_\lambda^-|^2\dd x
  \le q\int_{A_\lambda}u_\lambda^{q-1}(D_\lambda^-)^2\dd x .
  \label{kv:ext-energy}
\end{equation}
Indeed, the forcing contributes \(-\delta F_\lambda D_\lambda^-\le0\),
and \(u_\lambda^q-u^q\le q u_\lambda^{q-1}D_\lambda^-\) on \(A_\lambda\).
To justify the test at infinity, insert a squared radial cutoff equal to one
for \(\rho<L\) and zero for \(\rho>2L\), with gradient bounded by \(C/L\).
For fixed \(\lambda\), positivity of \(U\) and boundedness near the origin give
\(W_\lambda^-\le U_\lambda=O(\rho^{-m})\). The integrals of the squared
cutoff gradient times the squared negative part are \(O(L^{-m})\) in the
weighted bulk and \(O(L^{-m-2(1-s)})\) on the flat boundary. Young's
inequality absorbs an arbitrarily small fraction of the gradient energies.
Letting \(L\to\infty\) and then letting that fraction tend to zero gives
\eqref{kv:ext-energy}. Its right-hand side is finite since
\(D_\lambda^-\le u_\lambda\) and \(u_\lambda=O(r^{-m})\).

Extend \(W_\lambda^-\) by zero inside the hemisphere, where its trace
vanishes. The weighted Sobolev trace inequality \cite{Case} bounds
\(\|D_\lambda^-\|_{L^P(E_\lambda)}^2\) by a constant times the bulk
energy. Applying H\"older's inequality in \eqref{kv:ext-energy} and using
\((q-1)n/(2s)=P\), we obtain
\begin{equation}
  \|D_\lambda^-\|_{L^P(E_\lambda)}^2
  \le C\left(\int_{A_\lambda}u_\lambda^P\dd x\right)^{2s/n}
       \|D_\lambda^-\|_{L^P(E_\lambda)}^2 .
  \label{kv:ext-smallness}
\end{equation}
The constant is independent of \(\lambda\). Whenever the coefficient on the
right is less than one, \eqref{kv:ext-smallness} gives \(D_\lambda^-=0\);
then \eqref{kv:ext-energy} gives \(W_\lambda^-=0\).

Since \(mP=2n\), inversion gives the exact mass identities
\begin{equation}
  \int_{E_\lambda}u_\lambda^P\dd x=\int_{B_\lambda}u^P\dd y,
  \qquad
  \int_{|x|>M}u_\lambda^P\dd x=\int_{B_{\lambda^2/M}}u^P\dd y
  \quad(M>\lambda).
  \label{kv:ext-inversion}
\end{equation}
The first identity starts the comparison for all sufficiently small
\(\lambda\). The second makes the exterior tail uniformly small for
\(\lambda\le R\) by taking \(M\) large.

Let \(\lambda_*\le R\) be the supremum of the radii up to which
\(W_\lambda\ge0\) for every preceding radius. By continuity
\(W_{\lambda_*}\ge0\) in \(\Omega_{\lambda_*}\) and on its flat boundary.
Its flat trace is strictly positive on \(E_{\lambda_*}\). Indeed, at a
zero of that trace, \(\Delta D_{\lambda_*}\ge0\), while
\(\mathcal N_s W_{\lambda_*}\le0\) because the extension is nonnegative above
the zero. For the latter sign, a strictly positive conormal derivative
would force \(\partial_tW_{\lambda_*}<0\) for small \(t>0\).
Thus \eqref{kv:ext-boundary} would give \(0\ge\delta F_{\lambda_*}>0\).

If \(\lambda_*<R\), then
\[
  \frac{\mathrm d}{\mathrm dr}\bigl(r^{m/2}u(r\omega)\bigr)
  =\tfrac12 r^{m/2-1}Z(r\omega)>0\qquad(0<r<R).
\]
Comparing \(r\) with \(\lambda^2/r\) on each ray gives
\(D_\lambda>0\) for \(\lambda<r\le R\) whenever \(\lambda<R\).
Choose \(M>R\) large enough that the tail in \eqref{kv:ext-inversion}
makes the coefficient in \eqref{kv:ext-smallness} less than one.
On the compact annulus \(R\le r\le M\), strict positivity at
\(\lambda_*\) persists for nearby radii. Hence, for all
\(\lambda>\lambda_*\) sufficiently close to \(\lambda_*\),
the negative set is contained in \(\{r>M\}\). Equations
\eqref{kv:ext-smallness} and \eqref{kv:ext-energy} give \(W_\lambda\ge0\),
contradicting the definition of \(\lambda_*\).
It follows that \(\lambda_*=R\). In particular \(D_R>0\) on \(E_R\);
the interior strong maximum principle also gives \(W_R>0\) in \(\Omega_R\).

Finally, the derivative at the sphere is strictly positive. In fact,
In the half-annulus \(R<\rho<2R,\ t>0\), take \(b(X)=\rho-R\).
A direct computation gives
\[
  \operatorname{div}(w\nabla b)=\frac{n+1-2s}{\rho}\,w>0,
  \qquad
  \mathcal N_s b-\delta\Delta_x b(\cdot,0)=-\frac{\delta(n-1)}r<0
  \quad(R<r<2R).
\]
On the closed outer hemisphere \(\rho=2R,\ t\ge0\), \(W_R\) has
a strictly positive minimum. Choose \(\varepsilon>0\) so that
\(V=W_R-\varepsilon b\ge0\) there. On the inner hemisphere \(V=0\).
A negative minimum in the open half-annulus is impossible since
\(\operatorname{div}(w\nabla V)<0\). At a negative minimum on its
flat boundary, the same one-sided derivative argument gives
\(\mathcal N_s V\le0\), and \(\Delta_xV(\cdot,0)\ge0\). But \eqref{kv:ext-boundary}
and \(D_R\ge0\) give
\[
  \mathcal N_s V-\delta\Delta_x V(\cdot,0)
  =u^q-u_R^q+\delta F_R+\frac{\varepsilon\delta(n-1)}r>0 .
\]
Thus \(V\ge0\) throughout the closed half-annulus. Taking its flat trace
gives \(D_R(r\omega)\ge\varepsilon(r-R)\) for \(R<r<2R\). Since
\(D_R(R\omega)=0\), its exterior derivative satisfies
\[
  0<\varepsilon\le\partial_rD_R(R\omega)
  =2\partial_ru(R\omega)+\frac mR u(R\omega)
  =\frac{Z(R\omega)}R .
\]
Taking \(R\omega=\xi\) contradicts \eqref{kv:forbidden}. Translation
invariance gives the assertion for a general center.
\end{proof}

\begin{proposition}[Decay away from a superlevel set]\label{kv:coredecay}
There are constants $\varepsilon_*,C>0$, depending only on $n,s$,
with the following property. For every positive classical solution
of \eqref{eq:main} at $q=q_s$ and every $0<\tau\le\varepsilon_*$,
the set $S_\tau=\{u\ge\tau\}$ is nonempty and
\[
 u(x)\le C\bigl(1+\operatorname{dist}(x,S_\tau)\bigr)^{-a}
 \qquad(x\in\R^n).
\]
\end{proposition}

\begin{proof}
We first prove that there exist $\varepsilon_*,L_*>0$, depending
only on $n,s$, such that
\begin{equation}\label{kv:smallvaluegrowth}
 u(x)\le\varepsilon_*
 \quad\Longrightarrow\quad
 \sup_{B_{L_*u(x)^{-1/a}}(x)}u>2u(x).
\end{equation}
If this fails, for each $j$ we can find a solution $u_j$ and a point
$x_j$ with $H_j=u_j(x_j)\le1/j$ and $u_j\le2H_j$ throughout
$B_{jH_j^{-1/a}}(x_j)$. Put $\rho_j=H_j^{-1/a}$ and
$v_j(x)=H_j^{-1}u_j(x_j+\rho_j x)$. Then $v_j(0)=1$ and
$v_j\le2$ on $B_j$. Since $\rho_j^{2s}H_j^{q-1}=1$,
\[
 (-\Delta)^sv_j-\delta_j\Delta v_j=v_j^q,\qquad
 \delta_j=\rho_j^{-2\beta}\longrightarrow0 .
\]
Lemmas~\ref{pre:green} and~\ref{pre:compact} give a subsequence
converging in $C^2_{\rm loc}(\R^n)$ to a bounded positive solution
of the pure fractional equation. This is the bubble $V$ in
\eqref{kv:bubble}, for some center $z$ and scale $\ell$.

Choose $\ell<R_0<\ell\sqrt{n/(2\beta)}$, which is possible since
$2\beta<n$. By \eqref{kv:bubble} and $C^2$ convergence,
$\Delta v_j<0$ on $\overline{B_{R_0}(z)}$ for large $j$. Moreover
$\mathcal D_zv_j>0$ on $\overline{B_{\ell/2}(z)}$ and
$\mathcal D_zv_j<0$ on $\partial B_{R_0}(z)$. The first sphere
centered at $z$ on which $\mathcal D_zv_j$ vanishes has radius
between $\ell/2$ and $R_0$. Its ball satisfies \eqref{kv:forbidden}
for $u=v_j$, contradicting Lemma~\ref{kv:local} since $\delta_j>0$.
This proves \eqref{kv:smallvaluegrowth}.

Starting at $x_0=x$ with $u(x)<\tau$, apply
\eqref{kv:smallvaluegrowth} until a point of $S_\tau$ is reached.
Each step more than doubles the value of $u$, so this takes only
finitely many steps. Thus $S_\tau$ is nonempty and
\[
 \operatorname{dist}(x,S_\tau)
 \le L_*u(x)^{-1/a}\sum_{k=0}^\infty 2^{-k/a}
 =\frac{L_*}{1-2^{-1/a}}u(x)^{-1/a}.
\]
This gives the asserted decay when the distance is at least one.
At smaller distances use the global bound in Lemma~\ref{pre:bounds}.
\end{proof}

\section{The critical Pohozaev identity and decay}\label{sec:pohozaev}

Set $q=q_s$, $a=(n-2s)/2$, and $\beta=1-s$. Then $a(q+1)=n$ and
$aq=n-a$. We will show that an entire solution with finite gradient
energy would give a singular solution of the pure fractional equation
whose Pohozaev flux is bounded below by a positive constant on every
sphere. We first relate this flux to the gradient energy on a ball.

\subsection{The identity on a ball}
Let $0<\delta\le1$ and let $v\in L_{2s}$ be a positive classical
solution of $L_\delta v=v^q$. Its fractional Laplacian is the nonnegative function
\[
 h=(-\Delta)^s v=v^q+\delta\Delta v=K_\delta*v^q .
\]
By \eqref{pre:riesz-resolvent} and Tonelli's theorem,
\[
 I_{2s}*h=(I_{2s}*K_\delta)*v^q=\Gamma_\delta*v^q=v .
\]
Lemma~\ref{pre:regularity} and the equation give local smoothness
of $v$ and $h$.

When the dilation derivative of $v=I_{2s}*h$ is integrated over
$B_r$, the contributions from pairs of source points in $B_r$ cancel.
The pairs on opposite sides of $\partial B_r$ contribute
\begin{equation}\label{po:cross}
 D_r(h)=a\kappa_{n,s}\int_{|x|<r}\!\int_{|z|>r}
   \frac{|z|^2-|x|^2}{|x-z|^{2a+2}}h(x)h(z)\dd z\dd x\ge0 .
\end{equation}
The local part contributes the boundary term
\begin{equation}\label{po:localB}
 \mathcal B_v(r)=\int_{\partial B_r}
   \left(avv_r+rv_r^2-\tfrac r2|\nabla v|^2\right)\dd S,
 \qquad v_r=\frac{x\cdot\nabla v}{r}.
\end{equation}

\begin{lemma}[Pohozaev identity on a ball]\label{po:identity}
For every $r>0$, $D_r(h)$ is finite and
\begin{equation}\label{po:mixed}
 D_r(h)+\delta\beta\int_{B_r}|\nabla v|^2\dd x
   =\frac r{q+1}\int_{\partial B_r}v^{q+1}\dd S
     +\delta\mathcal B_v(r).
\end{equation}
\end{lemma}
\begin{proof}
Let $I_\varepsilon(y)=\kappa_{n,s}\max\{|y|,\varepsilon\}^{-2a}$,
with $0<\varepsilon<1$. This kernel agrees with $I_{2s}$ off
$B_\varepsilon$ and is constant inside. Since $I_{2s}-I_\varepsilon$
is supported on $B_\varepsilon$, differentiation of its convolution
with $h$ can be transferred to $h$. Thus
\[
 \|v-I_\varepsilon*h\|_{C^1(\overline B_r)}
 \le\|h\|_{C^1(\overline B_{r+1})}\int_{B_\varepsilon}I_{2s}(y)\dd y
 \le C_{r,h}\varepsilon^{n-2a}=C_{r,h}\varepsilon^{2s}.
\]
The continuity of $I_\varepsilon$ across $|y|=\varepsilon$ allows
us to use its ordinary derivative on either side. For $|x-z|\ne\varepsilon$,
\[
 (a+x\cdot\nabla_x)I_\varepsilon(x-z)
 =a\kappa_{n,s}
 \begin{cases}
  \varepsilon^{-2a}, & |x-z|<\varepsilon,\\[2pt]
  (|z|^2-|x|^2)|x-z|^{-2a-2}, & |x-z|>\varepsilon .
 \end{cases}
\]
For $|x|\le r$ and $|z|>2r+2$, the kernel and its first derivative
are bounded by $C_r I_{2s}(z)$, integrable against $h$ since $v(0)<\infty$.

Set $v_\varepsilon=I_\varepsilon*h$ and
\[
T_\varepsilon
:=\int_{B_r}(av_\varepsilon+x\cdot\nabla v_\varepsilon)h(x)\dd x.
\]
Integrating the displayed derivative against $h(x)h(z)$ over
$B_r\times\R^n$, and separating the regions
$|x-z|<\varepsilon$, $x,z\in B_r$, and $|x|<r<|z|$, gives
\[
T_\varepsilon=E_\varepsilon+J_\varepsilon+D_{r,\varepsilon},
\]
where
\[
\begin{aligned}
E_\varepsilon
&:=a\kappa_{n,s}\varepsilon^{-2a}
\int_{B_r}h(x)
\int_{B_\varepsilon(x)}h(z)\dd z\dd x,\\
J_\varepsilon
&:=a\kappa_{n,s}
\iint_{\substack{x,z\in B_r\\|x-z|>\varepsilon}}
\frac{|z|^2-|x|^2}{|x-z|^{2a+2}}
h(x)h(z)\dd z\dd x,\\
D_{r,\varepsilon}
&:=a\kappa_{n,s}
\iint_{\substack{|x|<r<|z|\\|x-z|>\varepsilon}}
\frac{|z|^2-|x|^2}{|x-z|^{2a+2}}
h(x)h(z)\dd z\dd x.
\end{aligned}
\]
For fixed $\varepsilon>0$, these integrals are finite by local
boundedness of $h$ and the preceding tail estimate.

Since $0<\varepsilon<1$, we have
$B_\varepsilon(x)\subset B_{r+1}$ for $x\in B_r$.
Using $h\ge0$ and $n-2a=2s$, we obtain
\[
\begin{aligned}
0\le E_\varepsilon
&\le a\kappa_{n,s}\varepsilon^{-2a}
\|h\|_{L^\infty(B_{r+1})}|B_\varepsilon|
\int_{B_r}h(x)\dd x\\
&\le C_{r,h}\varepsilon^{n-2a}
=C_{r,h}\varepsilon^{2s}
\longrightarrow0.
\end{aligned}
\]

The domain
$\{(x,z)\in B_r\times B_r:|x-z|>\varepsilon\}$
is invariant under $(x,z)\mapsto(z,x)$, whereas
\[
\frac{|x|^2-|z|^2}{|z-x|^{2a+2}}h(z)h(x)
=-\frac{|z|^2-|x|^2}{|x-z|^{2a+2}}h(x)h(z).
\]
Thus, by absolute integrability of the truncated integral,
\[
J_\varepsilon=-J_\varepsilon,\qquad J_\varepsilon=0.
\]
Consequently,
\[
D_{r,\varepsilon}=T_\varepsilon-E_\varepsilon.
\]

On the remaining region,
\[
|x|<r<|z|
\quad\Longrightarrow\quad
(|z|^2-|x|^2)h(x)h(z)\ge0.
\]
The domains increase as $\varepsilon\downarrow0$, so monotone
convergence gives
\[
D_{r,\varepsilon}\uparrow
a\kappa_{n,s}
\int_{|x|<r}\int_{|z|>r}
\frac{|z|^2-|x|^2}{|x-z|^{2a+2}}
h(x)h(z)\dd z\dd x
=D_r(h),
\]
initially allowing an infinite limit.

The preceding $C^1$ estimate gives
\[
\|v_\varepsilon-v\|_{C^1(\overline B_r)}
\le C_{r,h}\varepsilon^{2s}.
\]
Therefore
\[
\begin{aligned}
&\left|T_\varepsilon
-\int_{B_r}(av+x\cdot\nabla v)h(x)\dd x\right|\\
&\qquad\le
\left(
a\|v_\varepsilon-v\|_{L^\infty(B_r)}
+r\|\nabla v_\varepsilon-\nabla v\|_{L^\infty(B_r)}
\right)\int_{B_r}h(x)\dd x
\longrightarrow0.
\end{aligned}
\]
Since $v$, $\nabla v$, and $h$ are bounded on $\overline B_r$,
this limiting integral is finite. Combining the preceding limits,
\[
D_r(h)
=\lim_{\varepsilon\downarrow0}D_{r,\varepsilon}
=\lim_{\varepsilon\downarrow0}(T_\varepsilon-E_\varepsilon)
<\infty,
\]
and hence
\begin{equation}\label{po:dilation}
\int_{B_r}(av+x\cdot\nabla v)h\dd x=D_r(h).
\end{equation}

Substitute $h=v^q+\delta\Delta v$. Integrating the nonlinear term
by parts leaves
\[
 \int_{B_r}(av+x\cdot\nabla v)v^q\dd x
 =\frac r{q+1}\int_{\partial B_r}v^{q+1}\dd S
   +\left(a-\frac n{q+1}\right)\int_{B_r}v^{q+1}\dd x
 =\frac r{q+1}\int_{\partial B_r}v^{q+1}\dd S .
\]
For the local term use
$\nabla(x\cdot\nabla v)\cdot\nabla v
=|\nabla v|^2+\frac12x\cdot\nabla|\nabla v|^2$. Thus
\[
 \begin{aligned}
 \int_{B_r}(av+x\cdot\nabla v)\Delta v\dd x
 &=\int_{\partial B_r}(av+rv_r)v_r\dd S
   -(a+1)\int_{B_r}|\nabla v|^2\dd x
   -\tfrac12\int_{B_r}x\cdot\nabla|\nabla v|^2\dd x \\
 &=\mathcal B_v(r)+\left(\tfrac{n-2}{2}-a\right)
       \int_{B_r}|\nabla v|^2\dd x .
 \end{aligned}
\]
Since $(n-2)/2-a=-\beta$, this proves \eqref{po:mixed}.
\end{proof}

\begin{lemma}[Gradient energy from an annular bound]\label{ct:annulus}
If $0<\delta\le1$ and $v\le A$ on $1<|x|<2$, then
\begin{equation}\label{po:annular-control}
 |\mathcal B_v(3/2)|+D_{3/2}(h)+
  \delta\int_{B_{3/2}}|\nabla v|^2\dd x\le C_A ,
\end{equation}
where $C_A$ depends only on $n,s,A$. In particular, a positive
solution of $L_1u=u^q$ satisfying $u(x)\le AR^{-a}$ on
$R<|x-z|<2R$ at some $R\ge1$ obeys
\begin{equation}\label{ct:annulus-energy}
 \int_{B_{3R/2}(z)}|\nabla u|^2\dd x\le C_A .
\end{equation}
\end{lemma}
\begin{proof}
Lemma~\ref{pre:regularity} gives $|v|+|\nabla v|\le C_A$ on
$\partial B_{3/2}$. The right side of \eqref{po:mixed} is therefore
bounded there, and both terms on the left are nonnegative. This
gives \eqref{po:annular-control}. For the second assertion apply
this estimate to $v_R(x)=R^a u(z+Rx)$ with
$\delta_R=R^{-2\beta}$. Indeed $L_{\delta_R}v_R=v_R^q$, and
$2a+2-n=2\beta$ gives
\begin{equation}\label{po:energy-scaling}
 \delta_R\int_{B_r}|\nabla v_R|^2\dd x
      =\int_{B_{Rr}(z)}|\nabla u|^2\dd x .
\end{equation}
\end{proof}

\subsection{The limit at large scales}
A solution with critical decay has finite gradient energy by the
preceding lemma. Under rescaling, this energy appears in the
Pohozaev identity for the limiting fractional solution.

\begin{proposition}[Critical decay and finite gradient energy]
\label{po:decay}\label{po:finite-dirichlet}
No positive classical solution of $L_1u=u^{q_s}$ in $L_{2s}$
satisfies either $u(x)\le C(1+|x|)^{-a}$ or
$\int_{\R^n}|\nabla u|^2\dd x<\infty$.
\end{proposition}
\begin{proof}
First suppose $\int_{\R^n}|\nabla u|^2\dd x<\infty$.
By \eqref{pre:finite-gradient}, $u\in L^{2^*}(\R^n)$. The gradient bound
in Lemma~\ref{pre:bounds} gives $u(x)\to0$ at infinity. Otherwise
there would be infinitely many disjoint balls of fixed radius on
which $u$ exceeds a fixed positive constant. Choose
$0<\tau\le\varepsilon_*$ so that $S_\tau=\{u\ge\tau\}$ is nonempty.
This set is bounded, whence $\operatorname{dist}(x,S_\tau)\ge|x|/2$
for all sufficiently large $|x|$. Proposition~\ref{kv:coredecay}
therefore gives $u(x)\le C(1+|x|)^{-a}$. Conversely, assuming $u(x)\le C(1+|x|)^{-a}$,
take $v_R(x)=R^au(Rx)$, $R\ge1$. Then $L_{\delta_R}v_R=v_R^q$ and critical decay gives
$$v_R(x)\le C|x|^{-a},~v_R(x)^q\le C|x|^{-aq}.$$
On every fixed annulus, Lemma~\ref{pre:regularity} gives a uniform
$C^{1,s/2}$ bound. Writing $m=n-2s$, the source near the origin
is integrable because $b<n$, and the source at infinity is
integrable against the Green kernel because $m+b=n+a>n$.
Rescaling the gradient bound back to $u$ yields
\[
|\nabla u(x)|\le C|x|^{-a-1}\qquad(|x|\ge1),
\qquad A:=\int_{\R^n}|\nabla u|^2\dd x\in(0,\infty).
\]

By Lemma~\ref{pre:regularity}, along a sequence $R_j\to\infty$,
$v_{R_j}\to w$ locally in $C^1$ off the origin.
For fixed $x\ne0$, the integrand in
$$v_R(x)=\int\Gamma_{\delta_R}(x-z)v_R(z)^q\dd z$$
is bounded by $C|x-z|^{-2a}|z|^{-aq}$ which is integrable in $\R^n$.
Since $\Gamma_{\delta_R}\to I_{2s}$ off zero, dominated convergence
gives
\begin{equation}\label{po:w}
 w=I_{2s}*w^q,\qquad 0\le w(x)\le C|x|^{-a}\quad(x\ne0).
\end{equation}

We next pass to the ball identity. The source
$h_R=K_{\delta_R}*v_R^q$ has a convenient expression because
$K_{\delta_R}(z)=R^nK_1(Rz)$. For $x\ne0$, by Fatou's lemma,
\[
 h_{R_j}(x)=\int_{\R^n}K_1(y)v_{R_j}(x-y/R_j)^q\dd y,\qquad
 \liminf_{j\to\infty}h_{R_j}(x)\ge w(x)^q .
\]
Applying Fatou once more to the nonnegative integrand in
\eqref{po:cross} gives
\[D_r(w^q)\le\liminf_jD_r(h_{R_j}).\]
For each fixed $r>0$ the traces converge uniformly on $\partial B_r$,
and the local $C^1$ bounds give $\delta_{R_j}\mathcal B_{v_{R_j}}(r)\to0$.
Since $\delta_{R_j}\int_{B_r}|\nabla v_{R_j}|^2
=\int_{B_{R_jr}}|\nabla u|^2\to A$, identity \eqref{po:mixed} yields
\begin{equation}\label{po:limit}
 P_w(r):=\frac r{q+1}\int_{\partial B_r}w^{q+1}\dd S-D_r(w^q)
       \ge\beta A>0 \qquad(r>0).
\end{equation}

In particular $w\ne0$, and the positive Riesz kernel in \eqref{po:w}
gives $w>0$ off zero. As $D_r(w^q)\ge0$, for every $\rho>0$ we have
\[
 \int_{B_\rho}w^{q+1}\dd x
   =\int_0^\rho\!\int_{\partial B_r}w^{q+1}\dd S\dd r
   \ge(q+1)\beta A\int_0^\rho\frac{\dd r}{r}=\infty .
\]
The solution is smooth off zero by Lemma~\ref{pre:regularity}.
Since $n(q-1)/(2s)=q+1$, this divergence makes the origin its only
finite singularity in the sense of Chen--Li--Ou~\cite{CLOsing}.
Applying their symmetry theorem to $\kappa_{n,s}^{1/(q-1)}w$ gives
radial symmetry about zero. For a radial solution the flux cannot have
a uniform positive lower bound, by Lemma~\ref{po:cylinder} below.
This contradicts \eqref{po:limit}.
\end{proof}

The following Lemma describes the flux of a radial fractional solution.

\begin{lemma}[A bound for the radial flux]\label{po:cylinder}
Let $w$ be a positive smooth radial solution of \eqref{po:w} on
$\R^n\setminus\{0\}$. Then $P_w(r)$ is finite for every $r>0$ and
$\inf_{r>0}P_w(r)\le0$.
\end{lemma}
\begin{proof}
	Recall that $a+aq=n$ and $a(q+1)=n$. Using radial notation for $w$, put
	\[
	r=e^t,\qquad v(t)=e^{at}w(e^t),\qquad f(t)=v(t)^q .
	\]
	By \eqref{po:w}, $0<v(t)\le C$ for every $t\in\R$, so $f$ is bounded.
	In the Riesz equation at $x=e^te_1$, substitute $z=e^\sigma\omega$,
	where $\omega\in\mathbb S^{n-1}$ and $\omega_1=e_1\cdot\omega$.
	Then
	\[
	\dd z=e^{n\sigma}\dd\sigma\dd\omega,\qquad
	w(z)^q=e^{-aq\sigma}f(\sigma),
	\]
	and
	\[
	|e^te_1-e^\sigma\omega|^2
	=2e^{t+\sigma}\bigl(\cosh(t-\sigma)-\omega_1\bigr).
	\]
	Multiplication by $e^{at}$ cancels the exponential factors, since
	\[
	e^{at}e^{-a(t+\sigma)}e^{-aq\sigma}e^{n\sigma}
	=e^{(n-a-aq)\sigma}=1.
	\]
	Therefore
	\[
	v(t)=\int_{\R}k(t-\sigma)f(\sigma)\dd\sigma,\qquad
	k(t)=\kappa_{n,s}\int_{\mathbb S^{n-1}}
	[2(\cosh t-\omega_1)]^{-a}\dd\omega .
	\]
	This radial kernel also appears in \cite{ACDFGW}. It is even and
	tends to zero as $|t|\to\infty$. Reversing the polar substitution
	at $t=0$ gives its mass
	\[
	M:=\int_{\R}k=\kappa_{n,s}\int_{\R^n}|e_1-z|^{-2a}|z|^{-aq}\dd z .
	\]
	Near $0$ the singular exponent is $aq=n-a<n$, and near $e_1$ it is
	$2a=n-2s<n$. At infinity the integrand is
	$O(|z|^{-(2a+aq)})=O(|z|^{-n-a})$. Thus $0<M<\infty$.
	
	In \eqref{po:cross}, put $x=e^\tau\theta$, $z=e^\sigma\omega$,
	where $\tau<t<\sigma$. Then
	\[
	|z|^2-|x|^2=2e^{\tau+\sigma}\sinh(\sigma-\tau),\qquad
	|x-z|^2=2e^{\tau+\sigma}\big(\cosh(\sigma-\tau)-\theta\cdot\omega\big).
	\]
	The two Jacobians and the two factors of $w^q$ contribute
	$e^{(n-aq)(\tau+\sigma)}=e^{a(\tau+\sigma)}$, which cancels
	the factor $e^{-a(\tau+\sigma)}$ from the quotient
	$(|z|^2-|x|^2)/|x-z|^{2a+2}$. For each fixed $\theta$,
	rotational invariance allows us to replace $\theta$ by $e_1$
	in the $\omega$-integral. Differentiating $k$ gives
	\[
	-k'(t)=2a\kappa_{n,s}\sinh t
	\int_{\mathbb S^{n-1}}
	[2(\cosh t-\omega_1)]^{-a-1}\dd\omega>0 .
	\]
	By definition \eqref{po:cross},
	\[
	\frac{D_{e^t}(w^q)}{|\mathbb{S}^{n-1}|}
	=\int_{\tau<t<\sigma}[-k'(\sigma-\tau)]f(\tau)f(\sigma)
	\dd\tau\dd\sigma .
	\]
	Since $k(+\infty)=0$, the fundamental theorem of calculus gives
	\[
		\int_t^\infty[-k'(\sigma-\tau)]\dd\sigma=k(t-\tau),\,\tau<t;~
		\int_{-\infty}^t[-k'(\sigma-\tau)]\dd\tau=k(\sigma-t),\,\sigma>t.
	\]
	By Tonelli's theorem and evenness of $k$,
	\[
	\int_{\tau<t<\sigma}[-k'(\sigma-\tau)]\dd\tau\dd\sigma
	=\int_{-\infty}^t k(t-\tau)\dd\tau=\frac M2 .
	\]
	It follows that
	\[
	0\le D_{e^t}(w^q)\le \frac{M|\mathbb{S}^{n-1}|}{2}\|f\|_\infty^2<\infty.
	\]
	The sphere integral in $P_w(e^t)$ is finite as well, since $w$
	is smooth on $\partial B_{e^t}$.
	
	Let $\ell=\inf_{\R}v\ge0$. Since $f=v^q\ge\ell^q$, the convolution
	equation gives
	\[
	v(t)\ge M\ell^q\quad(t\in\R),\qquad M\ell^q\le\ell .
	\]
	Expanding $(f(\tau)-\ell^q)(f(\sigma)-\ell^q)\ge0$ gives
	\[
	f(\tau)f(\sigma)
	\ge\ell^q\bigl(f(\tau)+f(\sigma)\bigr)-\ell^{2q}.
	\]
	Integrate this inequality against $-k'(\sigma-\tau)$ on
	$\{\tau<t<\sigma\}$. The one-variable integrals computed above give
	\[ \frac{D_{e^t}(w^q)}{|\mathbb{S}^{n-1}|}\ge \ell^q\left[
	\int_{-\infty}^t k(t-\tau)f(\tau)\dd\tau
	+\int_t^\infty k(\sigma-t)f(\sigma)\dd\sigma
	\right]-\frac M2\ell^{2q}
	=\ell^qv(t)-\frac M2\ell^{2q},
	\]
	because $k$ is even and the two half-line integrals sum to
	$(k*f)(t)=v(t)$.
	
	By radiality and $a(q+1)=n$,
	\[
	e^t\int_{\partial B_{e^t}}w^{q+1}\dd S
	=|\mathbb{S}^{n-1}|e^{nt}w(e^t)^{q+1}=|\mathbb{S}^{n-1}|v(t)^{q+1}.
	\]
	The definition of $P_w$ in \eqref{po:limit} now yields
	\[
	\frac{P_w(e^t)}{|\mathbb{S}^{n-1}|}
	\le\frac{v(t)^{q+1}}{q+1}-\ell^qv(t)+\frac M2\ell^{2q}.
	\]
	Choose $t_j\in\R$ with $v(t_j)\to\ell$. Multiplying
	$M\ell^q\le\ell$ by $\ell^q$ gives $M\ell^{2q}\le\ell^{q+1}$,
	including the case $\ell=0$. Consequently
	\[
		\frac1S\inf_{r>0}P_w(r)
		\le\limsup_{j\to\infty}\frac{P_w(e^{t_j})}{|\mathbb{S}^{n-1}|}
		\le\left(\frac1{q+1}-1+\frac12\right)\ell^{q+1}
		=-\frac{q-1}{2(q+1)}\ell^{q+1}\le0 .
	\]
\end{proof}
\section{Nonexistence at the fractional critical exponent}\label{ct:section}

Suppose that $u>0$ solves $L_1u=u^{q_s}$. Write
\[
 q=q_s=\frac{n+2s}{n-2s},\qquad
 a=\frac{n-2s}{2},\qquad \beta=1-s,\qquad \theta=1-\frac1n.
\]
Fix $0<2\tau<u(0)$ with $2\tau\le\varepsilon_*$ as in Proposition~\ref{kv:coredecay} and set
\[
 H=\{u\ge2\tau\},\qquad
 M(R)=|B_R\cap\{u>\tau\}|,\qquad
 E(R)=\int_{B_R}u^{q+1}\dd x .
\]
All constants below are independent of $R$ and may depend on $u$ and $\tau$.
We will derive incompatible upper and lower bounds of $M(R)$ as $R\to\infty$.

Lemmas~\ref{pre:mass} and~\ref{pre:bounds}, and
Proposition~\ref{kv:coredecay}, give
\begin{equation}\label{ct:mass}
 	\int_{B_r(z)}u^q\dd x\le Cr^a
       \quad(r\ge1,\ z\in\R^n),\qquad
   \|u\|_\infty+\|\nabla u\|_\infty\le C,
\end{equation}
\begin{equation}\label{ct:core-decay}
	u(x)\le C_\tau\bigl(1+\dist(x,H)\bigr)^{-a}.
\end{equation}
Choose $0<r_\tau\le\min\big\{\dfrac14,\dfrac{\tau}{2\|\nabla u\|_\infty+1}\big\}$,
For $z\in H$, we have $u(x)>\tau,\,\forall x\in B_{r_\tau}(z)$. Since $0\in H$,
\begin{equation}\label{ct:upper-count}
 0<|B_{r_\tau}|\le M(R) \le\tau^{-q}\int_{B_R}u^q\dd x \le C_\tau R^a\qquad(R\ge1).
\end{equation}

\subsection{The energy in terms of the superlevel volume}

We first claim
\begin{equation}\label{ct:no-empty-eq}
 \exists A>3\quad
 \forall z\in H,\ r\ge1\quad
 \exists z'\in H:\qquad 2r\le|z'-z|\le(A-1)r.
\end{equation}
If it fails, there exist $z_j\in H$ and $r_j\ge1$ such that
\[
 H\cap\{x:2r_j\le|x-z_j|\le jr_j\}=\varnothing.
\]
Put $R_j=\dfrac{jr_j}{4}\ge\dfrac j4\longrightarrow\infty.$ For $j\ge16$,
\[
 \begin{aligned}
 R_j<|x-z_j|<2R_j
 \ \Longrightarrow\
 \dist(x,H)\ge\min\{R_j-2r_j,\ jr_j-2R_j\}
\ \Longrightarrow\ \dist(x,H)\ge\frac{R_j}{2}.
 \end{aligned}
\]
Thus \eqref{ct:core-decay} and Lemma~\ref{ct:annulus} yield
\[
 \sup_{R_j<|x-z_j|<2R_j}u(x)\le C_\tau R_j^{-a}
 \quad\Longrightarrow\quad
 \int_{B_{3R_j/2}(z_j)}|\nabla u|^2\dd x\le C_\tau .
\]
By Lemma~\ref{pre:compact}, along a subsequence,
\[
 u(z_j+\cdot)\longrightarrow v\quad\text{in }C^1_{\rm loc},
 \qquad L_1v=v^q,\qquad v(0)\ge2\tau.
\]
The Green representation gives $v>0$. For each fixed $L>0$,
\[
 \int_{B_L}|\nabla v|^2\dd x
 =\lim_{j\to\infty}\int_{B_L(z_j)}|\nabla u|^2\dd x
 \le C_\tau.
\]
Sending $L\to\infty$ yields $\nabla v\in L^2(\R^n)$, contradicting to Proposition~\ref{po:finite-dirichlet}. This proves
\eqref{ct:no-empty-eq}.

For fixed $R\ge1$, let $r_k=A^k$, $k\ge0$, and define
\[
 N_k(R)=
 \max\left\{N:
 \begin{array}{l}
 z_1,\ldots,z_N\in H,\quad B_{r_k}(z_i)\subset B_{4R},\\
 B_{r_k}(z_i)\cap B_{r_k}(z_j)=\varnothing\quad(i\ne j)
 \end{array}\right\}.
\]
\eqref{ct:no-empty-eq} implies $B_r(z)\cap B_r(z')=\varnothing,\,
 B_r(z)\cup B_r(z')\subset B_{Ar}(z)$. Applying this inclusion to every ball of
 a maximizing family at scale $r_{k+1}$ gives

\[
 2N_{k+1}(R)\le N_k(R).
\]
At scale $r_0=1$, by the choice of $r_\tau$,
\[
 \bigsqcup_{i=1}^{N_0(R)}B_{r_\tau}(z_i)
 \subset B_{4R}\cap\{u>\tau\}
 \quad\Longrightarrow\quad |B_{r_\tau}| N_0(R)\le M(4R).
\]
Hence
\begin{equation}\label{ct:power-lower}
	N_k(R)\le2^{-k}N_0(R)\le\frac{2^{-k}}{|B_{r_\tau}|}M(4R).
\end{equation}
With $R=A^k$, the ball $B_{A^k}(0)$ is admissible, so
\begin{equation}\label{ct:volume-divergence}
 N_k(A^k)\ge1
 \quad\Longrightarrow\quad M(4A^k)\ge |B_{r_\tau}|2^k
 \quad\Longrightarrow\quad M(R)\longrightarrow\infty.
\end{equation}

For the energy bound, set
\[
 d(x)=\dist(x,H),\qquad
 S_k=\{x\in B_R:r_k\le1+d(x)<Ar_k\}.
\]
Then
\[
 B_R=\bigsqcup_{k\ge0}S_k,\qquad
 u^{q+1}(x)\le C_\tau r_k^{-a(q+1)}
             =C_\tau r_k^{-n}\quad(x\in S_k).
\]
Fix a maximizing family $\{B_{r_k}(z_i)\}_{i=1}^{N_k(R)}$.
For $x\in S_k$, choose $z\in H$ with $|x-z|=d(x)$. Since $0\in H$,
\[
 d(x)\le|x|<R,\qquad |z|<2R,\qquad r_k\le1+d(x)\le2R.
\]
Therefore
\[
 B_{r_k}(z)\subset B_{4R}
 \quad\Longrightarrow\quad
 \exists i:\ B_{r_k}(z)\cap B_{r_k}(z_i)\ne\varnothing,
\]
where the last implication follows from maximality. Thus
\[
 |x-z_i|\le d(x)+|z-z_i|<(A+2)r_k,\qquad
 S_k\subset\bigcup_{i=1}^{N_k(R)}B_{(A+2)r_k}(z_i).
\]
Writing $\omega_n=|B_1|$, we obtain
\[
	\int_{S_k}u^{q+1}\dd x \le C_\tau r_k^{-n}|S_k|
	\le C_\tau r_k^{-n}N_k(R)\omega_n(A+2)^nr_k^n\le C_\tau2^{-k}M(4R).
\]
Summing over $k$ gives
\begin{equation}\label{ct:energy-count-eq}
	\int_{B_R}u^{q+1}\dd x=\sum_{k\ge0}\int_{S_k}u^{q+1}\dd x
	\le C_\tau M(4R)\sum_{k\ge0}2^{-k}
	\le C_\tau M(4R).
\end{equation}

\subsection{A lower bound for the resolvent term}

Set
\[
 v_R(x)=R^au(Rx),\qquad \delta_R=R^{-2\beta},\qquad Q_R=Q[v_R].
\]
Then
\[
 L_{\delta_R}v_R=v_R^q,\qquad
 K_{\delta_R}(x-y)=R^nK_1(Rx-Ry).
\]
In \eqref{pr:Qt}, the change of variables $X=Rx$, $Y=Ry$ gives 
5\begin{equation}\label{ct:unscaled-cost}
 Q_R=\frac12\iint_{B_R\times B_R}K_1(X-Y)
 [u(X)^q-u(Y)^q][u(X)-u(Y)]\dd X\dd Y .
\end{equation}
Choose $L\ge1$ so large that
\[
 C(2/\tau)^qL^a\le\frac12\omega_nL^n,
\]
which is possible because $a<n$. By \eqref{ct:mass}, for every $X\in\R^n$,
\[
	|B_L(X)\cap\{u>\tau/2\}|\le(2/\tau)^q\int_{B_L(X)}u^q\dd Y
	\le C(2/\tau)^qL^a\le\frac12|B_L|.
\]
Set $G_X:=B_L(X)\cap\{u\le\tau/2\}$, then $|G_X|\ge\frac12|B_L|.$
For $R\ge2L$, if we restrict the integral in \eqref{ct:unscaled-cost} to
$X\in B_{R/2}\cap\{u>\tau\},\,Y\in G_X$, there hold
\[
	X,Y\in B_R,~K_1(X-Y)\ge K_1(L)>0,~u(X)-u(Y)\ge\tau/2,~u(X)^q-u(Y)^q\ge\tau^q-(\tau/2)^q.
\]
The integrand in \eqref{ct:unscaled-cost} is nonnegative. Hence
\begin{equation}\label{ct:core-cost-eq}
	Q_R\ge c_\tau M(R/2),\qquad
 c_\tau=\frac{|B_L|K_1(L)}4
       \bigl[\tau^q-(\tau/2)^q\bigr]\frac{\tau}{2}>0.
\end{equation}

We return to the original scale. Since $q=q_s$, we have
$2n/(q+1)=n-2s$. The term containing $F(1)$ in
\eqref{pr:coercivity-bound} vanishes. On the other hand,
$2a+2s=n=a(q+1)$, whence
\[
 \delta_R\int_{B_1}|\nabla v_R|^2\dd x
 =R^{2s-2+2a+2-n}\int_{B_R}|\nabla u|^2\dd X
 =\int_{B_R}|\nabla u|^2\dd X,\qquad
 \int_{B_2}v_R^{q+1}\dd x=E(2R).
\]
Proposition~\ref{pr:coercivity} therefore yields, for every $R\ge1$,
\begin{equation}\label{ct:physical}
 \int_{B_R}|\nabla u|^2\dd x+Q_R
 \le C\bigl(1+E(2R)\bigr)^\theta,\qquad \theta=1-\frac1n .
\end{equation}
The factor $\delta_R$ in the estimate for $v_R$ is exactly the
factor needed to recover the Dirichlet integral of $u$.

\begin{lemma}\label{ct:lower}
For the radius $L$ chosen in the preceding subsection,
\begin{equation}\label{ct:lowerbound}
 \frac{\tau^2}{8L^2}M(R/2)
       \le\int_{B_R}|\nabla u|^2\dd x\qquad(R\ge2L).
\end{equation}
\end{lemma}
\begin{proof}
Fix $x\in B_{R/2}$ with $u(x)>\tau$. Since $|G_x|\ge |B_L|/2$,
at least half the vectors $y\in B_L$ satisfy $u(x+y)\le\tau/2$.
For each such $y$ we have $|u(x+y)-u(x)|\ge\tau/2$. Hence
\[
 \frac{\tau^2}{8}|B_L| M(R/2)
 \le \int_{B_L}\int_{B_{R/2}}|u(x+y)-u(x)|^2\dd x\dd y .
\]
For the reverse estimate integrate along the segment from $x$ to
$x+y$ and apply the Cauchy--Schwarz inequality to obtain
\[
 |u(x+y)-u(x)|^2
 =\left|\int_0^1 y\cdot\nabla u(x+ty)\dd t\right|^2
 \le |y|^2\int_0^1|\nabla u(x+ty)|^2\dd t .
\]
Since $B_{R/2}+ty\subset B_R$ whenever $R\ge2L$, $y\in B_L$ and
$0\le t\le1$, integration first in $x$ gives
\begin{align*}
 \int_{B_L}\int_{B_{R/2}}|u(x+y)-u(x)|^2\dd x\dd y
 &\le\int_{B_L}|y|^2\int_0^1
      \int_{B_{R/2}+ty}|\nabla u(\xi)|^2\dd\xi\dd t\dd y\\
 &\le L^2|B_L|\int_{B_R}|\nabla u|^2\dd x .
\end{align*}
Comparison proves \eqref{ct:lowerbound}.
\end{proof}

\begin{proof}[Conclusion of Theorem~\ref{thm:main}\textup{(i)} at $q=q_s$]
For $R\ge2L$, the bounds \eqref{ct:lowerbound} and
\eqref{ct:core-cost-eq} each control $M(R/2)$. Combining them with
\eqref{ct:physical} and using \eqref{ct:energy-count-eq} at radius
$2R$ gives
\begin{align*}
 M(R/2)&\le C_\tau\left(\int_{B_R}|\nabla u|^2\dd x+Q_R\right)\\
 &\le C_\tau\bigl(1+E(2R)\bigr)^\theta
 \le C_\tau\bigl(1+M(8R)\bigr)^\theta .
\end{align*}
Set $Y(r)=1+M(r)$ and take $R=2r$. Increasing $C\ge1$ if necessary,
we obtain
\begin{equation}\label{ct:count-pressure}
 Y(r)\le C Y(16r)^\theta,\qquad
 Y(r)\le C r^a\qquad(r\ge L),
\end{equation}
where the second inequality follows from \eqref{ct:upper-count}.
As in Lemma~\ref{pr:good-radii}, iterate the first inequality $k$ times and use the second one only
at the last radius. This gives
\[
 Y(r)\le C^{1+\theta+\cdots+\theta^{k-1}}Y(16^kr)^{\theta^k}
 \le C^{(1-\theta^k)/(1-\theta)}
            \bigl(C16^{ak}r^a\bigr)^{\theta^k}.
\]
For fixed $r\ge L$ the logarithm of the last factor is
$\theta^k(\log C+ak\log16+a\log r)$, which tends to zero as
$k\to\infty$. Thus $Y(r)\le C^{1/(1-\theta)}$ independently of $r$.
This contradicts \eqref{ct:volume-divergence}.

Finally, if a nonnegative, nonzero solution vanishes at $x_0$, then
$-\Delta u(x_0)\le0$ and
\[
 (-\Delta)^su(x_0)
 =-c_{n,s}\int_{\R^n}\frac{u(y)}{|x_0-y|^{n+2s}}\dd y<0 .
\]
This contradicts $L_1u(x_0)=u(x_0)^q=0$. Every nontrivial
nonnegative solution would therefore be positive, which completes
the proof.
\end{proof}

\section{Existence above the fractional critical exponent}\label{sec:existence}

Write $2_s^*=q_s+1$ and $2^*=q_1+1$, and denote the inner product
corresponding to \eqref{eq:energy-space} by $(\cdot,\cdot)_{\mathcal E}$.
We use the Sobolev embeddings $\mathcal E\hookrightarrow L^p$ for
$2_s^*\le p\le2^*$. For a classical solution in $\mathcal E$,
the weak equation extends to every compactly supported $H^1$ test
by smooth approximation, since $u^q$ is locally bounded.

\subsection{The identities for finite-energy solutions}

\begin{proposition}[Energy and Pohozaev identities]\label{ex:energy}\label{ex:energy-range}
Let $u$ be a nonzero nonnegative classical solution of \eqref{eq:main}.
Suppose that its two Dirichlet integrals are finite,
\[
 A=\int_{\R^n}|\nabla u|^2,\qquad B=\frac{c_{n,s}}{2}
 \iint_{\R^{2n}}\frac{|u(x)-u(y)|^2}{|x-y|^{n+2s}}\dd x\dd y.
\]
Then $u\in\mathcal E\cap L^{q+1}(\R^n)$ and
\begin{equation}\label{ex:ground-identities}
 A+B=\int u^{q+1},\qquad
 \frac{n-2}{2}A+\frac{n-2s}{2}B=\frac n{q+1}\int u^{q+1}.
\end{equation}
In particular, $q_s<q<q_1$.
\end{proposition}
\begin{proof}
At a zero of $u$ we would have $-\Delta u\le0$ and
$(-\Delta)^su<0$. Thus $u>0$. Lemma~\ref{pre:green} gives
\[
 f=u^q,\qquad u=\Gamma_1*f,\qquad g=(-\Delta)^su=K_1*f\ge0.
\]
By \eqref{pre:finite-gradient}, $u\in L^{2^*}$. For $t>0$ put
$u_t=(u-t)_+$. Then $u_t\in H^1(\R^n)\subset\mathcal E$, since
$\int u_t^2\le t^{2-2^*}\int u^{2^*}$ and
$\nabla u_t=\mathbf1_{\{u>t\}}\nabla u$. For $u-u_t=\min\{u,t\}$, the gradient
$\mathbf1_{\{u\le t\}}\nabla u$ tends to zero in $L^2$. The
two-point differences tend to zero pointwise and are bounded in
absolute value by $|u(x)-u(y)|$. Dominated convergence
applies to the fractional energy. Hence $u_t$ is Cauchy in
$\mathcal E$ as $t\downarrow0$, with limit $u$ by its local
uniform convergence and the Sobolev embedding.

Choose a radial nonincreasing $\chi\in C_c^\infty(B_2)$ equal to
one on $B_1$, with $0\le\chi\le1$, and write $\chi_R(x)=\chi(x/R)$.
For fixed $t$ the tests $\chi_Ru_t$ increase to $u_t$ and converge
to it in $H^1$ as $R\to\infty$. Testing $L_1u=f$ and
$(-\Delta)^su=g$ gives
\[
 \int f u_t=(u,u_t)_{\mathcal E},\qquad
 \int g u_t=\int (-\Delta)^{s/2}u\,(-\Delta)^{s/2}u_t .
\]
Indeed, positivity of $f,g$ permits monotone convergence on the
left in both tests. Letting $t\downarrow0$ and using the strong
energy convergence on the right now yields
\[
 \int uf=A+B<\infty,\qquad \int ug=B .
\]

For the second identity apply \eqref{pr:field} with $X_R(x)=x\chi_R(x)$.
Its divergence tends to $n$, and for $x\ne y$ the quotient
$(X_R(x)-X_R(y))\cdot(x-y)/|x-y|^2$ tends to one. Both are bounded
uniformly because $\|DX_R\|_\infty\le C$. For the double integral
we use $J_1\le C\Gamma_1$ and
\[
 \iint \Gamma_1(x-y)f(x)f(y)\dd x\dd y=\int uf<\infty .
\]
Thus dominated convergence in \eqref{pr:field} gives
\begin{equation}\label{ex:inner-variation}
 \frac{2n}{q+1}\int uf=\int f(J_1*f).
\end{equation}
At $\delta=1$, identity \eqref{pre:kernel-identity} reads
$J_1*f=(n-2s)u-2(1-s)(u-K_1*u)$. By evenness of $K_1$ and
Tonelli's theorem, $\int f(K_1*u)=\int u(K_1*f)=\int ug=B$.
Consequently
\[
 \int f(J_1*f)=(n-2s)(A+B)-2(1-s)A=(n-2)A+(n-2s)B,
\]
which proves \eqref{ex:ground-identities}.

Both $A$ and $B$ are positive for a nonzero $u\in L^{q+1}$, so
\[
 \frac{n-2}{2}<\frac n{q+1}
 =\frac{(n-2)A+(n-2s)B}{2(A+B)}<\frac{n-2s}{2}.
\]
This gives $q_s<q<q_1$.
\end{proof}

\subsection{Ground states between the two exponents}

The weak existence result is known \cite{SHS,HS}. We include the
minimization and the regularity argument in the homogeneous
energy space used here.

\begin{lemma}[Regularity of nonnegative energy solutions]\label{ex:upgrade}
Suppose $q_s<q<q_1$ and $0\le U\in\mathcal E$ is a nonzero weak
solution of \eqref{eq:main}. Then $U$ has a bounded positive
classical representative and satisfies \eqref{ex:ground-identities}.
\end{lemma}
\begin{proof}
Write $p=q+1<2^*$ and $U_L=\min\{U,L\}$, where $L>0$.
For $k\ge1$ we test by $U U_L^{2k-2}$, with the convention that
this is $U$ at $k=1$. Both $U U_L^{2k-2}$ and $U U_L^{k-1}$ are
admissible energy functions. Indeed, each is a Lipschitz function
of $U$ vanishing at zero. Applied to a smooth compactly supported
approximation of $U$ (and extended by zero on negative arguments),
these Lipschitz functions give compactly supported $H^1$ functions
bounded in $\mathcal E$ and converging in $L^{2_s^*}$ to the
claimed composition. Weak compactness in $\mathcal E$ then yields
its membership.

By the chain rule,
\[
 |\nabla(U U_L^{k-1})|^2\le
 \frac{k^2}{2k-1}\,\nabla U\cdot\nabla(U U_L^{2k-2}).
\]
Below $U=L$, the two gradient expressions before the factor are
$k^2U^{2k-2}|\nabla U|^2$ and $(2k-1)U^{2k-2}|\nabla U|^2$.
Above that level they coincide, and $\nabla U=0$ almost
everywhere on the level set. Since $t\mapsto t\min\{t,L\}^{2k-2}$
is increasing on $[0,\infty)$, the fractional pairing with $U$
is nonnegative. The ordinary Sobolev inequality, the weak equation,
and H\"older's inequality now give
\[
 \|U U_L^{k-1}\|_{2^*}^2
 \le C k\int U^{p-2}(U U_L^{k-1})^2
 \le C k\|U\|_p^{p-2}\|U U_L^{k-1}\|_p^2.
\]
If $U\in L^{kp}$, letting $L\to\infty$ gives
\[
 \|U\|_{2^*k}\le
 (C k\|U\|_p^{p-2})^{1/(2k)}\|U\|_{pk}.
\]
Starting with $U\in L^p$, take $k_j=(2^*/p)^j$ successively
for $j=0,1,\ldots$. Since $2^*/p>1$, we have
$\sum_{j\ge0} k_j^{-1}=(1-p/2^*)^{-1}$ and
$\sum_{j\ge0}(\log k_j)/k_j<\infty$. Multiplying the estimates
and letting $j\to\infty$ gives
\[
 \|U\|_\infty\le C(n,p)\|U\|_p^{\,1+(p-2)/(2(1-p/2^*))}
       =C(n,p)\|U\|_p^{\,2p/[2n-p(n-2)]}.
\]

On every ball $U$ belongs to $H^1$ and its global fractional
seminorm is finite, as required in \cite[(2.1)]{SVWZ}. The source
$t\mapsto t_+^q$ is locally Lipschitz. The interior estimate of
\cite[Theorem~1.5]{SVWZ} therefore gives $U\in C^{2,\theta}_{\rm loc}$
for $0<\theta<1$. In applying their estimates here and below we
take $x=\rho y$ with $(c_{n,s}/2)\rho^{2-2s}=1$, so the fractional
double integral has coefficient one in the rescaled weak equation.
Boundedness ensures $U\in L_{2s}$, so the equation holds pointwise. At a zero one would have $-\Delta U\le0$ and
$(-\Delta)^sU<0$ since $U$ is nonnegative and nonzero. Thus
$U>0$, and Proposition~\ref{ex:energy} gives both identities.
\end{proof}

\begin{proof}[Completion of Theorem~\ref{thm:energy}\textup{(i)} and
Theorem~\ref{thm:main}\textup{(ii)} for $q_s<q<q_1$]
Set $p=q+1$ and
\[
 S=\inf_{v\in\mathcal E,\ \|v\|_p=1}\|v\|_{\mathcal E}^2.
\]
Sobolev interpolation and a smooth test function give $0<S<\infty$.
By density we can take a smooth compactly supported minimizing
sequence before taking absolute values and symmetric decreasing
rearrangements. These operations preserve the $L^p$ norm and
decrease both energies \cite[Lemma~3.2]{HS}. The resulting $v_j$
belong to $H^1$ with compact support, hence to $\mathcal E$.
Up to a subsequence, $v_j\rightharpoonup V$ in $\mathcal E$.
On each fixed ball the $L^{2_s^*}$ and gradient bounds give an $H^1$
bound. Rellich compactness thus gives $v_j\to V$ almost everywhere
along a subsequence, with $V$ again radial and radially nonincreasing.

The two endpoint Sobolev bounds also give an integrable majorant for
$v_j^p$. Indeed, radial monotonicity gives
$|B_r|v_j(r)^t\le\|v_j\|_t^t\le C$ for $t=2_s^*,2^*$, whence
\[
 v_j(r)^p\le C
 \begin{cases}
 r^{-np/2^*},&0<r\le1,\\
 r^{-np/2_s^*},&r>1.
 \end{cases}
\]
The first power is integrable at the origin because $p<2^*$,
and the second at infinity because $p>2_s^*$. Dominated convergence
now gives $\|V\|_p=\lim_j\|v_j\|_p=1$. Weak lower semicontinuity gives
$\|V\|_{\mathcal E}^2=S$. Variation under the constraint
$\|V\|_p=1$ gives $(V,\phi)_{\mathcal E}=S\int V^{p-1}\phi$
for all $\phi\in\mathcal E$, where the multiplier follows by
taking $\phi=V$. Thus $U=S^{1/(p-2)}V$
solves \eqref{eq:main} and $\|U\|_p^p=S^{p/(p-2)}$.

If $W$ is any nonzero weak solution for the odd nonlinearity, testing
by $W$ gives $\|W\|_{\mathcal E}^2=\|W\|_p^p$. Hence
\[
 S\le\|W\|_p^{p-2},\qquad
 \frac12\|W\|_{\mathcal E}^2-\frac1p\|W\|_p^p
 =\left(\frac12-\frac1p\right)\|W\|_p^p
 \ge\left(\frac12-\frac1p\right)S^{p/(p-2)}.
\]
Equality holds for $U$, so $U$ minimizes the action
\eqref{eq:action}. Lemma~\ref{ex:upgrade} makes $U$ bounded,
positive, and classical.
The radial estimate \eqref{pre:radial-decay} then gives
$U(r)\le Cr^{-2s/(q-1)}$ for $r\ge1$.
\end{proof}

\subsection{Solutions with prescribed central value}

Fix $q\ge q_1$ and $h>0$. On each ball we prescribe $u_R(0)=h$
and solve for a constant exterior value. A dilation inequality
determines its sign, and a compactly supported comparison function
bounds its size as $R\to\infty$.

\begin{lemma}\label{ex:ball-normalization}
For $R\ge1$ there are a constant $b_R>0$ and a continuous radial,
radially nonincreasing function $u_R$ such that $u_R-b_R\in H_0^1(B_R)$,
$u_R\in C^2(B_R)$, and
\begin{equation}\label{ex:ball-problem}
 \begin{cases}
 L_1u_R=u_R^q&\text{in }B_R,\\
 u_R=b_R&\text{in }\R^n\setminus B_R,
 \end{cases}
 \qquad b_R\le u_R\le u_R(0)=h.
\end{equation}
The exterior value satisfies
\begin{equation}\label{ex:shift-bound}
 0<b_R\le\bigl(h^{1-q}+c R^{2s}\bigr)^{-1/(q-1)},
 \qquad c=c(n,s,q)>0.
\end{equation}
\end{lemma}
\begin{proof}
Denote by $S_R f$ the solution of $L_1 v=f$ in $B_R$ with zero
exterior values. For $f\in C(\overline B_R)$ it is the unique
minimizer of
\[
 v\longmapsto \tfrac12\|v\|_{\mathcal E}^2-\int_{B_R}fv,
 \qquad v\in H_0^1(B_R),
\]
where functions are extended by zero. Poincar\'e's inequality
gives coercivity. If $f\ge0$, testing by the negative part $v^-=\max\{-v,0\}$ gives
$0\le\int fv^-=(v,v^-)_{\mathcal E}\le-\|v^-\|_{\mathcal E}^2$.
Thus $S_R$ preserves order and $|S_R f|\le\|f\|_\infty S_R1$.
It also takes bounded sets of data to relatively compact sets in
$C(\overline B_R)$. Indeed, the boundedness and boundary estimates
of \cite[Theorems~1.1 and~1.3]{SVWZ}, first for $S_R1$ and then
for $S_Rf/\|f\|_\infty$ if $f\ne0$, give
\[
 \|S_Rf\|_{C^{1,\theta}(\overline B_R)}
 \le C_{R,\theta}\|f\|_\infty,\qquad
 0<\theta<\min\{1,2-2s\}.
\]

If $f$ is nonnegative, radial, and nonincreasing, so is $S_Rf$.
In fact, the symmetric decreasing rearrangement of $v=S_Rf$
belongs to $H_0^1(B_R)$ and decreases both Dirichlet energies.
It increases $\int fv$ by the Hardy--Littlewood inequality,
as $f$ equals its rearrangement on extending it by zero.
Uniqueness of the minimizer therefore gives the assertion.

Consider now all $z\in C(\overline B_R)$ which are nonnegative,
radial, nonincreasing in $|x|$, and satisfy $z(0)=h$. They form a
nonempty closed convex set, and each satisfies $0\le z\le h$.
For such a trial function, solve once with source $z^q$, then
add a constant to restore the desired central value. This gives
the map
\[
 z\longmapsto\bigl[h+S_R(z^q)-S_R(z^q)(0)\bigr]_+ .
\]
The expression inside the positive part is radial and nonincreasing
and equals $h$ at zero. Taking the positive part therefore maps
the set into itself. For two trial functions $z,w$, the two
images differ in the supremum norm by at most
$2q h^{q-1}\|S_R1\|_\infty\|z-w\|_\infty$.
Compactness of $S_R$ gives relative compactness of the image. Schauder's
theorem \cite{Schauder1930} gives a fixed point $z$. Set
\[
 v=S_R(z^q),\qquad b_R=h-v(0).
\]
Then $v\ge0$ has zero exterior values, and the fixed-point equation
reads $z=(v+b_R)_+$ on $B_R$. In particular
$L_1v=(v+b_R)_+^q$ weakly in $B_R$.

To determine the sign of $b_R$, set $f(t)=(t+b_R)_+^q$ and
$F(t)=\int_0^t f(r)\dd r$. Write $A=\|\nabla v\|_2^2$ and
$B=\|(-\Delta)^{s/2}v\|_2^2$.
Testing by $v$ gives $A+B=\int vf(v)$. For $t>1$,
$v_t(x)=v(tx)$ is also in $H_0^1(B_R)$. Since its two energies
are $t^{2-n}A$ and $t^{2s-n}B$, Cauchy--Schwarz gives the
one-sided dilation inequality of \cite{RSnonexistence},
\begin{equation}\label{ex:dilation-bound}
 \int_{B_R}f(v)v_t=(v,v_t)_{\mathcal E}
 \le t^{1-n/2}A+t^{s-n/2}B,
 \qquad\text{with equality at }t=1.
\end{equation}
The zero extension of $v$ is Lipschitz by the boundary estimate.
The difference quotients $(v_t-v)/(t-1)$ on $B_R$ are bounded by
$R\|\nabla v\|_\infty$ and converge almost everywhere to
$x\cdot\nabla v$. The right derivative of the left-hand side at
$t=1$ is consequently $\int x\cdot\nabla F(v)=-n\int F(v)$,
because $F(v)=0$ on $\partial B_R$. Taking right derivatives in
\eqref{ex:dilation-bound} and using $n/(q+1)\le(n-2)/2$ gives
\[
 \frac n{q+1}(A+B)+(1-s)B
 \le \frac{n-2}{2}A+\frac{n-2s}{2}B\le n\int_{B_R}F(v).
\]
Here $(q+1)F(v)=(v+b_R)f(v)-(b_R)_+^{q+1}$. Since
$\int vf(v)=A+B$, subtraction yields
\[
 0<(1-s)B\le \frac{n b_R}{q+1}\int_{B_R}f(v).
\]
Indeed $v\not\equiv0$ because its source $z^q$ is positive at zero,
and $v$ has zero exterior values. Thus $b_R>0$ even at $q=q_1$.

Set $u_R=v+b_R$ on $\R^n$. This agrees with $z$ in $B_R$ and
equals $b_R$ outside. Constants are annihilated by both operators.
The interior estimate \cite[Theorem~1.5]{SVWZ} applied to $v$
with the locally Lipschitz nonlinearity $t\mapsto(t_++b_R)^q$
therefore gives $u_R\in C^2(B_R)$, with $L_1u_R=u_R^q$ pointwise.

It remains to compare $b_R$ with the prescribed height. For the
convex function $G(t)=t^{1-q}$ on $(0,\infty)$, the tangent
inequality gives $G(t)-G(r)\le G'(t)(t-r)$. Applying it inside
the fractional integral and using
$-\Delta G(u_R)=G'(u_R)(-\Delta u_R)-G''(u_R)|\nabla u_R|^2$
in the local term gives
\[
 L_1(u_R^{1-q})\le(1-q)u_R^{-q}L_1u_R=1-q
 \qquad\text{in }B_R.
\]
Fix $0\le\eta\in C_c^\infty(B_1)$ with $\eta(0)=1$. Since $R\ge1$,
\[
 L_1\!\left[R^{2s}\eta(\cdot/R)\right](x)
 =-R^{2s-2}(\Delta\eta)(x/R)+[(-\Delta)^s\eta](x/R)
 \le \|\Delta\eta\|_\infty+\|(-\Delta)^s\eta\|_\infty.
\]
Choose $c>0$ so that $c$ times this upper bound is at most $q-1$.
Then $u_R^{1-q}+cR^{2s}\eta(\cdot/R)$ has $L_1$ nonpositive in
$B_R$ and equals $b_R^{1-q}$ outside. If it exceeded this value,
at its interior maximum the local term would be nonnegative and
the fractional term strictly positive. Evaluation at zero therefore
gives $h^{1-q}+cR^{2s}\le b_R^{1-q}$, as claimed.
\end{proof}

\begin{proof}[Completion of Theorems~\ref{thm:main} and~\ref{thm:energy} for $q\ge q_1$]
Let $R\to\infty$ through the positive integers and take $u_R$
from Lemma~\ref{ex:ball-normalization}. Its exterior value tends to zero
by \eqref{ex:shift-bound}. Fix $L>0$. For $R>2L$,
the function $u_R$ belongs to $H^1(B_{2L})$, and its global
fractional seminorm equals the finite seminorm of
$u_R-b_R\in H^1(\R^n)$. These are exactly the energy assumptions
in \cite[(2.1)]{SVWZ} on $B_{2L}$. There $L_1u_R=u_R^q$, and
$0\le u_R\le h$ throughout $\R^n$. The interior estimate
\cite[Theorem~1.5, (1.12)]{SVWZ}, with source $t\mapsto t_+^q$,
therefore gives a uniform $C^{2,\theta}(\overline B_L)$ bound for
each $0<\theta<1$. Besides $n,s,L,\theta$, the constant depends only on $h$
and the $C^\theta$ norm of $t_+^q$ on $[-h,h]$.
A diagonal subsequence converges in $C^2_{\rm loc}$ to $u$ with
$0\le u\le u(0)=h$.

For $\phi\in C_c^\infty(\R^n)$ and all large $R$, the weak equation
reads $\int u_R L_1\phi=\int u_R^q\phi$, since constants are
annihilated by $L_1$. Here $L_1\phi\in L^1(\R^n)$, with tail
$O(|x|^{-n-2s})$. The bound $u_R\le h$ permits dominated convergence
on both sides, giving $L_1u=u^q$ in distributions. Since $u$ is
bounded and $C^2$, the symmetric integral for $(-\Delta)^su$ is
continuous locally, and the equation holds pointwise. The limit is radial and
radially nonincreasing. At any zero we would have $-\Delta u\le0$
and $(-\Delta)^su<0$ since $u(0)>0$. Thus $u>0$.
Boundedness gives $u\in L_{2s}$, and \eqref{pre:radial-decay}
gives $u(r)\le Cr^{-2s/(q-1)}$ for $r\ge1$.

Since $q\ge q_1$, Proposition~\ref{ex:energy} shows that the mixed
Dirichlet energy of every such solution is infinite.
\end{proof}

The same existence range holds for any fixed coefficients
$c_1,c_2>0$ in front of the two diffusion terms. Indeed, if $v$
solves \eqref{eq:main}, put $u(x)=C v(dx)$ with
\[
 d=(c_2/c_1)^{1/(2-2s)},\qquad C=(c_1d^2)^{1/(q-1)} .
\]
Then $c_1d^2=c_2d^{2s}=C^{q-1}$, so
$-c_1\Delta u+c_2(-\Delta)^s u=u^q$. The inverse change of
variables gives the converse.

\medskip
\noindent\textbf{Declaration of AI use.}
The authors used ChatGPT (OpenAI) to assist with literature
searches, explore proof strategies, check mathematical arguments,
and improve the exposition.
The authors take full responsibility for the mathematical
content and the final version of the manuscript.

\bigskip
\noindent
\textsc{Zixuan Wang}\\
School of Mathematical Sciences, Shanghai Jiao Tong University,
Shanghai 200240, China\\
\textit{Email address:}
\href{mailto:math_wzx@sjtu.edu.cn}{\texttt{math\_wzx@sjtu.edu.cn}}

\medskip
\noindent
\textsc{Jiongduo Xie}\\
School of Mathematical Sciences, Shanghai Jiao Tong University,
Shanghai 200240, China\\
\textit{Email address:}
\href{mailto:jiongduoxie@outlook.com}{\texttt{jiongduoxie@outlook.com}}
\end{document}